\documentclass[onefignum,onetabnum]{siamart251216}
\usepackage[backend=biber,backref,style=alphabetic,maxalphanames=4,maxcitenames=99,maxbibnames=99,giveninits=true,url=false,doi=false,isbn=false,eprint=false,date=year]{biblatex}
\usepackage{amsmath}
\usepackage{pifont}
\usepackage{subfig}
\usepackage{xcolor}
\usepackage{amsfonts}
\usepackage{graphicx}
\usepackage{overpic}
\usepackage{esint}
\usepackage{epsfig}
\usepackage{todonotes}
\usepackage{tikz}
\usetikzlibrary{arrows}
\usetikzlibrary{fadings}
\usetikzlibrary{calc}
\usepackage{pgfplots}
\usepackage{pgfplotstable}
\pgfplotsset{compat=1.10}
\usepgfplotslibrary{fillbetween}
\usetikzlibrary{patterns}
\usetikzlibrary{external}
\usepackage{enumerate}
\usepackage{comment}
\usepackage{enumitem}
\usepackage{algpseudocode}
\usepackage{xcolor}
\newcommand{\R}{\mathbb R}

\usepackage{color}

\newcommand{\boxplotscale}{.55}

\definecolor{cSVDs}{RGB}{141, 8, 1}
\definecolor{cLU}{RGB}{227, 178, 60}
\definecolor{cIQR}{RGB}{0, 20, 83}
\definecolor{cILU}{RGB}{12, 155, 107}
\definecolor{cOS}{RGB}{251, 97, 7}
\definecolor{cSQR}{RGB}{67, 97, 238}
\definecolor{cSOS}{RGB}{247, 37, 133}
\definecolor{cSVD}{RGB}{27, 99, 110}
\definecolor{cminus}{RGB}{145, 0, 0}
\definecolor{cpos}{RGB}{79, 120, 59}
\definecolor{c5}{RGB}{191,67,66}
\definecolor{c50}{RGB}{231, 215, 193}
\definecolor{c100}{RGB}{167, 138, 127}
\definecolor{c500}{RGB}{115, 87, 81}
\definecolor{ceigen}{HTML}{B5A55E}
\definecolor{cbox2}{HTML}{101684}
\definecolor{cbox1}{HTML}{518D44}
\definecolor{cbox3}{HTML}{BA5526}
\definecolor{cband}{HTML}{06082D}
\definecolor{cextra}{HTML}{7195E5}

\pgfplotsset{
    numformat single/.style={pgf/number format/#1},
    numformat/.style={numformat single/.list={#1}},
    every axis/.append style={
         width = .5 \textwidth,
        height = .4 \textwidth,
        every tick/.style = {xtick pos = left},
        title style={font=\bfseries},
        label style={font=\small},
        ticklabel style={font=\footnotesize, align = center},
        legend style={font=\footnotesize},
        scaled y ticks = false,
    },
    every axis plot/.append style={
    every mark/.append style={solid,  fill opacity = .7, draw opacity = 1},
    50_line/.style = {mark=triangle, mark size = .1pt, color = cLU, dashed},
    100_line/.style={mark=square, mark size = .1pt, color = cIQR, densely dotted},
    200_line/.style={mark=o, mark size = .1pt, color = cbox1},
    300_line/.style={mark=pentagon, mark size = .1pt, color = cSVDs, dash dot dot},
    one_line/.style={mark=diamond, mark size = 3pt, color = cIQR},
    true_line/.style={mark=star, mark size = 3pt, color = cbox3, dash dot},
    flex_line/.style={mark=halfcircle, mark size = 1.5pt, color = cextra},
    itcurlf_line/.style={mark=-, mark size=3pt, color = cSQR},
    bs5_line/.style={mark=pentagon, mark size = .1pt, color = cbox3, dash dot dot},
    bs50_line/.style={mark=*, mark size = 2pt, color = cIQR},
    bs100_line/.style={mark=diamond, mark size = 3pt, color = orange, dashed},
    bs500_line/.style={mark=triangle, mark size = 3pt, color = black, densely dotted},
    }
}

\usepackage[normalem]{ulem}

\newcommand{\ignore}[1]{}
\newsiamthm{remark}{Remark}
\newsiamthm{example}{Example}
\crefname{remark}{remark}{remarks}
\Crefname{remark}{Remark}{Remarks}
\AddToHook{env/remark/begin}{\crefalias{theorem}{remark}}

\title{Divide-without-conquer:  an eigensolver exploiting localization}
\author{Diana Halikias\footnote{
Courant Institute, New York University, New York, NY 10012, USA, \texttt{diana.halikias@nyu.edu}.} \and Yuji Nakatsukasa \and Nathaniel Pritchard\footnote{Oxford University Mathematical Institute, Woodstock Road, Oxford OX2 6GG, UK, \texttt{yuji.nakatsukasa@maths.ox.ac.uk, npritch92895@gmail.com}}}

\begin{document}

\maketitle 
\begin{abstract}
    We propose a simple and highly parallelizable method for computing the eigenvalues and eigenvectors of a symmetric matrix $A \in \R^{n \times n}$ by exploiting eigenvector localization,  a characteristic property of many matrices arising in electronic structure calculations. Our method partitions the matrix into small blocks and solves the resulting small eigenvalue problems in parallel. The local solutions are then combined in a single step to resolve eigenvectors localized around block boundaries. We show that symmetric banded matrices with monotone, roughly graded diagonals have uniformly exponentially localized eigenvectors and prove explicit block-size and accuracy bounds for the algorithm in this setting, yielding  overall $\mathcal O(n)$ complexity and 
    $\mathcal O(\ell)$ complexity for computing $\ell$ eigenpairs.  Additionally, we prove that  eigenvector localization is equivalent in some sense to exponential off-diagonal decay of the spectral projector and empirically observe that a few QR iterations  can induce localization, suggesting the potential for broader applicability of our method. We confirm this theory and demonstrate the algorithm's effectiveness through several numerical experiments.
\end{abstract}

\section{Introduction} 
The symmetric eigenvalue problem $Ax=\lambda x$, where  $A=A^\top \in\mathbb{R}^{n\times n}$,
is a core problem in numerical linear algebra. It  arises in network analysis \cite{vonluxburg2007tutorial}, data science \cite{2002principal}, electronic structure equations \cite{rubensson2011methods, saad2010numerical,bowler2012mathcalon, BenziBoitoRazouk:2013}, optimization \cite{nocedal2006numerical},  computational chemistry \cite{holmes2016heatbath}, and  more. 

For dense matrices, eigensolvers typically reduce $A$ to tridiagonal form, and then rely on a combination of QR factorizations and divide-and-conquer methods \cite{golub1996matrix}, or multiple relatively robust representations~\cite{dhillon2004multiple}. These approaches have $\mathcal O(n^3)$ computational complexity, which can be reduced if only part of the spectrum is desired \cite{saad2011numerical}. For large sparse matrices, one can also use iterative methods such as the Lanczos method with shift-and-invert and restarting to efficiently find extremal eigenpairs~\cite{baitemplates}. In this case, the complexity depends on the cost of matrix-vector products, linear solves, and orthogonalization, as well as the number of iterations. It was recently shown that the sparsified power method can compute  the dominant eigenpair in $\mathcal O(1)$ time, provided that the column sparsity, spectral gap, initial overlap with the leading eigenvector, and compressibility of the leading eigenvector are all independent of $n$~\cite{hajlasz2026dimensionindependent}.

Our central motivation is a series of works studying the decay properties of large and sparse Hermitian matrices arising in quantum chemistry and solid-state physics. For electronic structure calculations concerning such matrices, bespoke analytic approaches enable methods that run in $\mathcal{O}(n)$ time \cite{bowler2012mathcalon,goedecker1999linear,rubensson2011methods, saad2010numerical}. 
For analytic functions of banded matrices, it is known that the off-diagonal entries decay rapidly~\cite{benzi2007decay,benzi2015decay}, and decay properties of spectral projectors are studied extensively in~\cite{BenziBoitoRazouk:2013}. Spectral projector decay has also been exploited to construct localized
bases for occupied subspaces~\cite{damle2015compressed}. We observe that this decay is closely related to the phenomenon of  eigenvector localization (see \Cref{sec:local-cond}), where the Euclidean norm of an eigenvector is concentrated on a small fraction of its components. Hence, our goal is to develop an $\mathcal O(n)$ eigensolver exploiting localization. 

We ask when individual eigenvectors concentrate in contiguous coordinate intervals and how to use that structure to compute \textit{all} eigenpairs, in contrast to  methods that target select eigenpairs~\cite{lin2017localized, hernandez2021greedy}. Anderson localization, where eigenfunctions decay in the physical site basis, is another source of such concentration~\cite{anderson1958absence,evers2008anderson}.

We present a two-pass method for computing the eigenvalues and eigenvectors of a symmetric matrix with localized eigenvectors. Our approach relies on block-wise partition of the matrix, similar to divide-and-conquer methods for  banded matrices \cite{cortinovis2022divideandconquer}. However, due to  localization, we do not need to recursively partition the matrix; the second phase corrects any eigenvector whose support overlaps blocks by solving another set of eigenvalue problems of roughly the same size as in the first step. Our algorithm is highly parallelizable, only requiring  sub-matrices to be sent between nodes on the order of the size of the localization width. It is also straightforward to implement, relying only on classical symmetric eigensolver routines.


Our theoretical contributions are two-fold. We first analyze sufficient conditions for eigenvector localization by proving 
an equivalence, up to conditioning, 
between off-diagonal decay of the spectral projector and localization. We also identify a particular class of matrices for which localization is guaranteed: banded, roughly graded matrices, a class that arises naturally in condensed matter physics~\cite{korsch_guess,mendez1988}. 
This leads to a method for estimating localization width, which  is an input parameter for our algorithm.  Second, we bound the error of the output of our algorithm when applied to banded, roughly graded matrices. 

We demonstrate the practicality of our algorithm with several numerical  experiments, showing that the $\mathcal{O}(n)$ scaling has a small constant factor; in one example, we test the algorithm on  a large ($2,000,000\times 2,000,000$) matrix. We also  examine how well our theory  estimates the localization parameter. Furthermore, we include a  set of experiments illustrating the possibility of incorporating our algorithm into a more general eigensolver by applying it to a general matrix after a small number of QR iterations, which is observed to exhibit eigenvector localization.

The paper is organized as follows. In \Cref{sec:localization}, we define eigenvector localization. We then provide  for sufficient and necessary conditions for eigenvector localization in \Cref{sec:local-cond}. Finally, we present our algorithm and bound its overall error in \Cref{sec:alg}. We  close with a demonstration of the algorithmic capabilities in \Cref{sec:exp}.

\subsection{Notation}
We denote the Frobenius and spectral norms of  a matrix  $A$ as $\|A\|_F$ and $\|A \|_2$, respectively.  Given $M \in \R^{m \times n}$ and two
index sets $I \subset \{1, \dots, m\}$ and $J \subset \{1, \dots, n \}$, we denote by $M(I, J)$ the principal submatrix for $M$ corresponding to the
row and column indices in $I$ and $J$. We use Matlab notation to describe  $M(:, J) := M(\{1, \dots, m \}, J)$ and $M(I, :) = M(I, \{1, \dots, n \})$.  The $i$th largest eigenvalue of a $A$ is $\lambda_i(A)$.
We normalize every eigenvector to have unit norm,  $\|x\|_2=1$.

\section{Localization and motivation}\label{sec:localization}

Our method exploits eigenvectors whose mass is concentrated near a
small number of neighboring coordinates. Localization is usually understood
relative to a fixed basis and ordering of the coordinates. Throughout, we use the following definition of localized eigenvectors.

\begin{definition}[Exponential eigenvector localization]
Let $x\in\mathbb{R}^n$ and let $j\in\{1,\ldots,n\}$. We say that $x$ is exponentially localized about $j$ if there exist constants $C>0$ and $\beta > 0$ such that
$$|x_k|
\leq
C e^{-\beta|k-j|}
\qquad
\text{for all }1\leq k\leq n.$$
\end{definition}

For a family of matrices, we call an orthonormal eigenbasis uniformly
localized when the same constants $C,\beta$ apply to all its
eigenvectors, independent of the matrix dimension. A related form of locality arises in electronic structure
calculations. Under suitable locality and spectral-gap assumptions,
the spectral projector onto the occupied states exhibits exponential
decay with spatial or graph distance~\cite[Section~8.5]{BenziBoitoRazouk:2013}.
This does not imply that the individual energy eigenvectors are
localized: localized orbitals spanning the occupied subspace may
instead be linear combinations of delocalized
eigenvectors~\cite{damle2015compressed}. We examine the relationship between these
notions of localization in~\Cref{sec:local-cond}.

We  prove that eigenvector localization holds for symmetric banded matrices with roughly graded diagonal, defined as follows. 
\begin{definition}[Roughly graded matrices]
We say that $A\in\mathbb{R}^{n\times n}$ is roughly graded if there exist constants $\mu>0$ and $\eta\geq 0$ such that
\begin{equation}\label{eq:rough_grading}
    |A_{i,i}-A_{j,j}|\geq \mu|i-j|-\eta,\qquad 1\leq i,j\leq n. 
\end{equation}
\end{definition}

For example, if $A_{i,i}=a-(i-1)d+e_i$ with $d>0$ and $|e_i|\leq\varepsilon_{\rm g}$, then \eqref{eq:rough_grading} holds with $\mu=d$ and $\eta=2\varepsilon_{\rm g}$. Our  analysis additionally
assumes that $A_{11}\ge\cdots\ge A_{nn}$. A concrete physical example is a
finite nearest-neighbor tight-binding chain in a nonzero uniform
electric field, whose diagonal is linearly graded, with the index
order chosen appropriately~\cite[Equation~(1)]{korsch_guess}.

For fixed bandwidth, grading parameters, and off-diagonal row-sum
bounds, these assumptions yield uniform localization bounds for
eigenvectors. They also justify using eigenvalue order to assign local eigenvectors
to neighboring blocks. The error analysis ultimately depends on
small boundary tails of these local eigenspaces; grading is a
sufficient condition that makes the tails and the required block size
explicit.

\section{Conditions for localization}\label{sec:local-cond}

In this section, we establish two main theoretical results regarding conditions for eigenvector localization. The first shows an equivalence, up to well-conditioned columns of the matrix, between off-diagonal decay of the spectral projector and  eigenvector localization. Secondly, we show that the eigenvectors of  banded matrices with roughly graded  diagonal are localized.

Localization of all eigenvectors  implies that the spectral projectors have off-diagonal decay, but the other direction is not  clear. For example, the identity matrix is a matrix with off-diagonal decay, however it can be factored as $VV^\top$ where the columns of $V$ 
 (which has orthonormal columns) 
are not localized. However, with the assumption that 
$V\in\mathbb{R}^{n\times r} (r\ll n)$ with orthonormal columns,
the rows of $V$ are well-conditioned, we can  show that $VV^\top$ having off-diagonal decay implies that the columns of $V$ are localized.  
It has been shown that the spectral projector of a banded matrix has exponential off-diagonal decay under mild assumptions~\cite{BenziBoitoRazouk:2013}.

We begin with the following proposition, which shows that localized eigenvectors result in off-diagonal decay of the spectral projector. 
\begin{proposition}\label{Thm:local_implies_decay}
Suppose that $V = [v_1,\ldots, v_r]$ has orthonormal columns, and each 
vector $v_\ell$ has exponential localization such that 
for each $\ell\in \{1,\ldots,r\}$, we have 
either $\left|\frac{(v_\ell)_i}{(v_\ell)_j}\right|\leq \exp(-C|i-j|)$ or 
$\left|\frac{(v_\ell)_i}{(v_\ell)_j}\right|\geq \exp(C|k-j|)$, for some $C>0$.   
Then $|VV^T|_{i,j}\leq r\exp(-C|i-j|)$.
\end{proposition}
\begin{proof}
By the assumption, and the trivial bound 
$\|v_\ell\|_\infty \leq 1$, 
for each pair $(i,j)$, 
we have either $(v_\ell)_i\leq \exp(-C|i-j|)$ or $(v_\ell)_j\leq \exp(-C|i-j|)$. Therefore 
we have $|v_\ell v_\ell^T|_{i,j}\leq \exp(-C|i-j|)$. 
Thus $|VV^T|_{i,j}\leq \sum_{\ell=1}^r\exp(-C|i-j|)=r\exp(-C|i-j|)$. 
\end{proof}

We now prove a result in the converse direction. 
\begin{theorem}\label{Thm:decay_implies_local}
Let $V$ be $n\times r$ orthonormal with $r<n$ ($r\ll n$), and suppose that $VV^T$ has entries that decay exponentially, i.e., the $(i,j)$ entry is bounded by $\exp(-\widehat C|i-j|)$ for some $\widehat C>0$. 
Then the number of rows of $V$ having norm larger than $\delta$ is bounded by 
$r+\frac{2}{\widehat C}r(\log\frac{1}{\delta}+\log nr )$.
\end{theorem}
\begin{proof} 
We can take (e.g. using the algorithm in~\cite{osinsky2025close}) a $r\times r$ row-submatrix of $V$, that is, $V_1 = V(I,:)$ where $|I|=r$, such that 
\begin{equation}\label{eq:osinsky}
\sigma_{\min}(V_1)\geq \frac{1}{\sqrt{1 + r(n-r)}}\geq 
\frac{1}{\sqrt{nr}}. 
\end{equation}
We then examine the matrix $W=V_1V^T\in\mathbb{R}^{r\times n}$, which is a row-submatrix of $VV^T$, so has exponentially small entries in the majority of its columns. To be more precise, for each $i\in I$, the row-vector $w_i: = V(i,:)V^T$ has entries $|w_{i,j}|\leq \exp(-\widehat C|i-j|)$ by assumption. 
The bound is greater than $\widehat\delta(<1)$ only when 
$-\widehat C|i-j|\geq \log\widehat\delta$, that is, $|i-j|\leq \frac{1}{\widehat C}\log\frac{1}{\widehat\delta}$. Therefore,  the vector $w_i$ has at most  $\ell:=1+2\frac{1}{\widehat C}\log\frac{1}{\widehat\delta}$ entries that are 
larger than $\widehat\delta$ 
in absolute value. 
Since this holds for each $i\in I$, we see that 
at most $r\ell$ columns of $W=V_1V^T$ have an entry at least $\widehat\delta$. That is,
at least $n-r\ell$ columns of $W$ 
have entries bounded by $\widehat\delta$
(we assume $n>r\ell$, which holds if $r\ll n$). 
Now recall that  $V^T = V_1^{-1}W$.  The $k$th column $V_1^{-1}W(:,k)$ has norm bounded by $\frac{1}{\sigma_{\min}(V_1)}\|W(:,k)\|_2\leq \sqrt{nr}\|W(:,k)\|_2$, where we used~\eqref{eq:osinsky}; putting these together, we conclude that $V$ has at least  $n-r\ell$ rows that have norm smaller than $r\sqrt{n}\widehat\delta$. 

We now set $\delta = r\sqrt{n}\widehat\delta$; then $\ell = 1+2\frac{1}{\widehat C}\log\frac{1}{\widehat\delta}
\leq 1+\frac{2}{\widehat C}(\log\frac{1}{\delta}+\log nr )$. 
\end{proof}
This result shows in particular that each normalized eigenvector has at least $n-r\ell$ elements bounded by $\delta$, implying localization in a small number of coordinates. However, it says nothing about their location.
We now consider the class of banded matrices that are roughly graded along the diagonal. We  prove that the eigenvectors of such matrices are localized in contiguous coordinates. The basic argument is captured by  the simplest example of a tridiagonal matrix with a linearly decreasing diagonal and ones on the off-diagonal. For exposition, we provide the analysis for this example first, before moving on to the more general setting. We provide a simplified proof of the more  general block-tridiagonal case given in~\cite{Nakatsukasa:2012} and focus on the eigenvector corresponding to the largest eigenvalue. 

\begin{example}
    Let $A$ be an $n \times n$ tridiagonal matrix with a graded, decreasing diagonal: $A_1 = n, A_2 = n-1, \dots, A_n = 1$, where $A_i$ denotes the $i$th diagonal entry of $A$, and  the superdiagonal and subdiagonal entries of $A$ are all 1. Let $Ax = \lambda x$ with $\|x\|_2 = 1$. We choose an index $1 \leq \ell \leq n-2$ such that  $\ell < \lambda - 3$, guaranteeing  that  $|\lambda - (k + 1) | > 2$ for all $1 \leq k \leq \ell $. We show that, for all $k = 1, \dots, \ell,$
    $$
    |x_{n - k} | \leq \prod_{i = k}^\ell \delta_i,
    $$
    where $$\delta_i = \frac{1}{ |\lambda - A_{n - i} | - 1}  = \frac{1}{ |\lambda - (i + 1)| - 1} .$$
    We show by induction that $ |x_{n - k}| \leq \delta_k |x_{n - (k + 1)}|$. For the base case, we  consider  the  $k = 1$ case and from the $n$th component of  $Ax = \lambda x$,  obtain the relation
    $$
    x_n = \frac{x_{n-1}} {\lambda - 1} \implies |x_n | \leq \frac{|x_{n-1}|}{|\lambda - 1|} \implies |x_n| \leq |x_{n-1}|
    $$
    using  $|\lambda-1| > 1$. Now, looking at the $(n-1)$th component and taking absolute values, we have 
    $$
    (\lambda-2)x_{n-1} = x_n + x_{n-2} \implies |\lambda-2| |x_{n-1}| \leq |x_n| + |x_{n-2}| \leq |x_{n-1}| + |x_{n-2}|. 
    $$
    Rearranging, we prove the base case:
    $$
    |x_{n-1}| \leq \frac{ |x_{n-2}|}{|\lambda-2| - 1} \implies |x_{n-1}| \leq \delta_1 |x_{n-2}|.
    $$
    
    Now, we assume that for $i = 1, 2, \dots, k-1$,  $|x_{n-i}| \leq \delta_i |x_{n - i -1}|$. We now show that  $|x_{n - k}|\leq \delta_{k} |x_{n- (k + 1)}|$. Then, write the $(n-k)$th component of $Ax = \lambda x$ as 
    $$
    x_{n - k + 1} + A_{n-k} x_{n - k} + x_{n - (k + 1)} = \lambda x_{n - k}
    $$
    and applying the fact $|x_{n - k + 1}| \leq |x_{n-k}|$ resulting from the inductive hypothesis yields
    $$
    |x_{n-k}| \leq \frac{ |x_{n - k + 1}|  + |x_{n - (k + 1)} |}{|\lambda - A_{n- k}|} \leq \frac{ |x_{n-k}| + |x_{n-(k+1)}|}{|\lambda - A_{n - k}|},$$
    which implies
    $$
    |x_{n-k} | \leq \frac{|x_{n-(k+1)}|}{|\lambda - A_{n-k}| - 1} = \delta_k | x_{n-(k+1)}|
    $$
    This holds for all $k = 1, \dots, \ell$. To prove the final result, we bound $|x_{n - k}|$:
    $$
    |x_{ n - k} | \leq \delta_k|x_{n - k-1}| \leq \delta_k \delta_{k+1} |x_{n- k- 2}|  \leq \cdots \leq \left( \prod_{i = k}^\ell \delta_i \right) |x_{n - \ell - 1}| \leq  \prod_{i = k}^\ell \delta_i,
    $$
    where the final inequality uses that $  |x_{n - \ell - 1}|  \leq 1$. 
\end{example}

Since each $\delta_i < 1$ in the prior example, the bound shows that the entries of $x$ decrease multiplicatively as their index moves away from the diagonal entries close to $\lambda$. This establishes one-sided decay; decay in the other direction is immediate from the analogous argument.  


The linearly decreasing diagonal is not strictly necessary for this type of argument to imply eigenvector localization. More generally, it is enough that, away from a localization center, the diagonal entries remain separated from the eigenvalue, while the one-sided off-diagonal row sums remain bounded.  To prove this fact, we first establish the following lemma, which is  stated in terms of blocks of size
$b$ emanating from the localization center to capture decay in both directions at once. 

\begin{lemma}\label{lemma:M_decay}

Let $A\in\mathbb R^{n\times n}$ be symmetric and $b$-banded, where
$b\geq 1$, and write $d_k=A_{kk}$. Define $\tau\geq0$ as the maximum one-sided off-diagonal row sum satisfying
\[
    \max_{1\le k\le n}
    \max\left\{
        \sum_{\ell<k}|A_{k\ell}|,
        \sum_{\ell>k}|A_{k\ell}|
    \right\}
    \leq \tau.
\]
Suppose that $Ax=\lambda x$ and $\|x\|_2=1$, and fix a center
$j\in\{1,\ldots,n\}$. Set $S:=\left\lfloor
\frac{\max\{j-1,n-j\}}{b}
\right\rfloor$, and for $s = 0, \dots S$, define the blocks, their maximal components, and their distance to  $\lambda$ as
$$
B_s:=\{k \in \{1, \dots, n \} :sb\leq |k-j|<(s+1)b\},
M_s:=\max_{k\in B_s}|x_k|, \  \delta_s:=\min_{k\in B_s}|d_k-\lambda|.
$$
Thus,  $\{B_0,\ldots,B_S\}$ are nonempty and form a partition of $\{1, \dots, n\}$. 
Suppose there exists $1 \leq s_0 \leq S$ such that  $\delta_s>2\tau$ for all $s_0 \leq s \leq S$. Then, $M_{s+1}\leq M_s$ for all $s_0 \leq s < S$. In particular,
\begin{equation}\label{eq:shell_contraction}
 M_{s+1}
 \leq
 \frac{\tau}{\delta_{s+1}-\tau}\,M_s \quad \text{for all} \quad s_0 \leq s < S.
\end{equation}
Consequently, if $\delta_s\geq D>2\tau$ for all $s\geq s_0$, then
\[
 M_s\leq q^{\,s-s_0}M_{s_0}, \quad \text{for all} \quad s_0 \leq s \leq S,
 \qquad \text{where} \quad 
 q:=\frac{\tau}{D-\tau}<1.
\]
\end{lemma}

\begin{proof}
Fix $1 \leq s \leq S$ and choose $k\in B_s$ such that $|x_k|=M_s$. Suppose  that $ s < S$. By the definition of $B_s$, $sb\leq |k-j|<(s+1)b$. We consider different cases depending on whether $k$ lies to the right or left of $j$.

Suppose first that $k>j$. Then, the indices $\ell<k$ lie in the direction of $j$, and if $A_{k\ell} \neq 0$, $k - \ell \leq b$ because $A$ is $b$-banded. For any such $\ell$, then, 
$$
\ell-j=(k-j)-(k-\ell).
$$
Since $sb\leq k-j<(s+1)b$ and $0<k-\ell\leq b$, we obtain
$$(s-1)b\leq \ell-j<(s+1)b \implies \ell\in B_{s-1}\cup B_s.
$$

On the other hand, if the indices $\ell > k$ lie away from $j$, the same argument implies that $\ell \in B_s \cup B_{s+1}$. We can repeat argument again in the case that $k < j$ to show that for the indices $\ell> k$ in the direction of $j$, $\ell \in B_{s-1} \cup B_s$, and otherwise, for $\ell < k$ away from $j$, $\ell \in B_{s} \cup B_{s+1}$.

Thus, without loss of generality, we let $k > j$ and consider the $k$th row of
$(A-\lambda I)x=0$. Taking absolute values yields
\begin{align*}
|d_k-\lambda|\,|x_k|
&\leq
\sum_{\ell<k}|A_{k\ell}|\,|x_\ell| +
\sum_{\ell>k}|A_{k\ell}|\,|x_\ell|\\
&\leq
\max\{M_{s-1},M_s\}
\sum_{\ell<k}|A_{k\ell}| +
\max\{M_s,M_{s+1}\}
\sum_{\ell>k}|A_{k\ell}|\\
&\leq
\tau\max\{M_{s-1},M_s\} +
\tau\max\{M_s,M_{s+1}\}.
\end{align*}
By the minimality of $\delta_s$, we have
\begin{equation}\label{eq:block_ineq}
 \delta_s M_s
 \leq
 \tau\max\{M_{s-1},M_s\}
 +\tau\max\{M_s,M_{s+1}\}.
\end{equation}

For the outermost block $s = S$, the same argument gives
\begin{equation}\label{eq}
\delta_S M_S
\leq
\tau\max\{M_{S-1},M_S\}
+
\tau M_S,
\end{equation}
because every index lying farther from $1 \leq j\leq n$ than $k$ must remain in $B_S$.

We first prove that the block maxima $M_s$ are nonincreasing for $s \geq s_0$. There can be no nonzero local maximum $M_s$ for $s\geq s_0$.
Indeed, if $M_s\geq M_{s-1}$ and $M_s\geq M_{s+1}$, then
\Cref{eq:block_ineq} and \Cref{eq} imply
$\delta_sM_s\leq2\tau M_s$, contradicting $\delta_s>2\tau$. 

Now suppose, toward a contradiction, that $M_{s+1}>M_s$ for some $s\geq s_0$.  Since
$M_{s+1}$ cannot be a nonzero local maximum, we must have
$M_{s+2}>M_{s+1}$.  Repeating this argument produces a strictly
increasing sequence up to the outermost block $B_S$. However, we again derive a contradiction in this case because \Cref{eq} would imply that $\delta_S \leq 2\tau$.  Thus, $M_{s+1}\leq M_s$ for all
$s\geq s_0$.

To prove the quantitative contraction, fix $s_0 \leq s < S$.  We apply \eqref{eq:block_ineq} to block $s+1$ to obtain $\delta_{s+1}M_{s+1} \leq \tau(M_s+M_{s+1})$. Rearranging proves \eqref{eq:shell_contraction}.  Iterating this inequality gives
$$
M_s\leq q^{s-s_0}M_{s_0},
\qquad
s_0\leq s\leq S.
$$
Since $D>2\tau$, we have $\tau<D-\tau$, and therefore $q<1$.
\end{proof}

Using the prior lemma, we show that a sufficient
matrix-level condition for eigenvector localization is a pairwise lower bound on the distance between two diagonal entries relative to their indices. 

\begin{theorem}
\label{thm:exp_decay}
Let $A,x,b,S,\lambda$, and $\tau$ be as in the setup of~\cref{lemma:M_decay}, with
\[
    j\in\operatorname*{arg\,min}_{1\le k\le n}|d_k-\lambda|.
\] Write $d_k=A_{kk}$, and let $\tau\geq0$ bound the one-sided
off-diagonal row sums of $A$. Suppose that, for some $\mu>0$ and
$\eta\geq0$,
\begin{equation}
\label{eq:rough_grading}
    |d_k-d_\ell|
    \ge \mu|k-\ell|-\eta,
    \qquad 1\le k,\ell\le n.
\end{equation}
Let $Ax=\lambda x$ with $\|x\|_2=1$, and choose
\[
    j\in\arg\min_{1\le k\le n}|d_k-\lambda|.
\]
Then $x$ is exponentially localized about $j$: for $\tau>0$, define
\[
    s_0=\left\lfloor\frac{4\tau+\eta}{\mu b}\right\rfloor+1,
    \qquad
    q=\frac{\tau}{\mu b s_0-\eta-3\tau},
\]
and
\[
    \beta=\frac{\log(1/q)}{b},
    \qquad
    C=q^{-s_0-(b-1)/b}.
\]
Then, $0<q<1$ and
\[
    |x_k|\le Ce^{-\beta|k-j|},
    \qquad 1\le k\le n.
\]
If $\tau=0$, then $x_k=0$ whenever $|k-j|>\eta/\mu$.
\end{theorem}

\begin{proof}
The $\tau = 0$ case is trivial. We assume throughout that $\tau > 0$. Gershgorin's theorem gives an index $i$ such that
$|d_i-\lambda|\leq2\tau$.  Then, by the definition of $j$, we have $|d_j-\lambda|\leq2\tau$. For $k\in B_s$, \eqref{eq:rough_grading} and the reverse triangle
inequality  yield
\[
 |d_k-\lambda|
 \geq |d_k-d_j|-|d_j-\lambda|
 \geq \mu sb-\eta-2\tau.
\]
Hence,
\begin{equation}\label{eq:rough_delta}
 \delta_s\geq\mu sb-\eta-2\tau.
\end{equation}
The definition of $s_0$ implies that 
$\mu s_0 b -\eta>4\tau$, so one can apply \cref{lemma:M_decay} by setting $D := \mu s_0b  - \eta - 2\tau > 2 \tau $, as this satisfies $\delta_s \geq D > 2\tau$ for all $s \geq s_0$. First, suppose $s_0 \leq S$. Then~\cref{lemma:M_decay} applies to $B_{s_0}, \dots, B_S$. Combining \eqref{eq:shell_contraction} and
\eqref{eq:rough_delta}, for $s_0 \leq s < S$ we obtain
\[
 M_{s+1}
 \leq
 \frac{\tau}{\mu(s+1)b-\eta-3\tau}M_s
 \leq qM_s,
\]
and note that $0 < q = \tau/(D - \tau) < 1$. Iterating this inequality and using the fact that $\|x\|_2 \leq 1$ implies $M_{s_0} \leq 1$, we obtain $M_s\leq q^{s-s_0}$ for $s_0 \leq s \leq S$.  If $k\in B_s$, then
$$
 s\geq\frac{|k-j|-(b-1)}{b},
 $$
and therefore $|x_k| \leq q^{s-s_0} \leq q^{-s_0-(b-1)/b}q^{|k-j|/b} =Ce^{-\beta|k-j|}$. For $s<s_0$, the same bound follows because by construction,  $|x_k| \leq 1 \leq Ce^{-\beta |k-j|}$. 

Finally, note that if $s_0 > S$, then all $s < s_0$, so the same argument applies. 
\end{proof}

\begin{remark}[Choice of localization center]
\label{rem:localization-center}
Under the hypotheses of \cref{thm:exp_decay}, with
$\tau>0$, the same constants $C,\beta$ give
\[
    |x_k|\le Ce^{-\beta|k-r|}
\]
for any center $r$ satisfying $|d_r-\lambda|\le2\tau$.
Indeed, the minimizing choice of center is used only to establish this
inequality, and Lemma~\ref{lemma:M_decay} permits an arbitrary center.
Since $\tau$ may be any upper bound on the one-sided row sums, the
constants can also be shared by contiguous principal blocks with the
same grading parameters.
\end{remark}

We can further simplify this result in some common situations. If the off-diagonal entries are bounded above by some constant, i.e., there exists $c> 0$ for which  $|A_{k\ell}|\leq c$ for all $k\neq\ell$, we have $\tau\leq bc$. For a linearly decreasing diagonal ($\eta=0$ and $\mu=d$),  taking
$\tau=bc$ reduces $s_0$ and $q$ to
$$
 s_0=\left\lfloor\frac{4c}{d}\right\rfloor+1,
 \qquad
 q=\frac{bc}{s_0bd-3bc}.
$$

In particular, to ensure $|x_k|\leq\varepsilon$, it is sufficient that
\begin{equation}\label{eq:window_size_bound}
 |k-j|
 \geq
 b s_0+(b-1)
 +\frac{b\log(1/\varepsilon)}{\log(1/q)}.
\end{equation}

Then, we obtain a bound on the index after which $x$'s entries  decay exponentially:

\begin{equation}\label{eq:window_size_bound}
    |k - j| \geq \left \lceil b\left \lfloor \frac{4c}{d} \right \rfloor +  2b -1 + \frac{b \log(1/\varepsilon)}{\log\left( \frac{ ( \lfloor \frac{4c}{d} \rfloor +1)d-3c}{c} \right)} \right \rceil
\end{equation}

As an example, plugging in $\varepsilon = 10^{-7}$ and $b = 2$ gives $|j - k | > 58$.

In the following remark, we describe the parameters for a banded matrix with a diagonal satisfying a notion of rough grading.
\begin{remark}
Condition \eqref{eq:rough_grading} includes the proposed notion of an
roughly graded diagonal. For example, if
\[
 d_k=a-(k-1)d+e_k,\qquad |e_k|\leq\varepsilon_{\rm g},
\]
then
\[
 |d_k-d_\ell|
 \geq d|k-\ell|-2\varepsilon_{\rm g},
\]
so \eqref{eq:rough_grading} holds with
$\mu=d$ and $\eta=2\varepsilon_{\rm g}$.  More generally, the linearly decreasing diagonal can be replaced by any monotone diagonal $g_k$ satisfying
$|g_k-g_\ell|\geq\mu|k-\ell|$, provided that
$|d_k-g_k|\leq\varepsilon_{\rm g}$.
\end{remark}

\section{The divide-without-conquer algorithm} \label{sec:alg}
Having established theoretical conditions for eigenvector localization, we now present our algorithm (\cref{alg:divide-wo-conquer}) for approximating the eigenvalues and eigenvectors of a matrix with localized eigenvectors. On such matrices, we exploit localization to dramatically reduce computational costs. The main idea is to partition the problem into many smaller subproblems of the same size, which can be solved cheaply and in parallel. Then, these solutions are merged together in a single step that implements another set of parallel eigensolves. Provided we choose a large enough estimate of the eigenvector localization, we do not need to recursively run this method on smaller blocks. Thus, one only needs to ``divide'' once, and the ``conquer'' step is essentially free. In practice, the parameter choice should be informed by any prior knowledge of localization width, for example guaranteed by~\cref{Thm:decay_implies_local} or~\cref{thm:exp_decay}. 

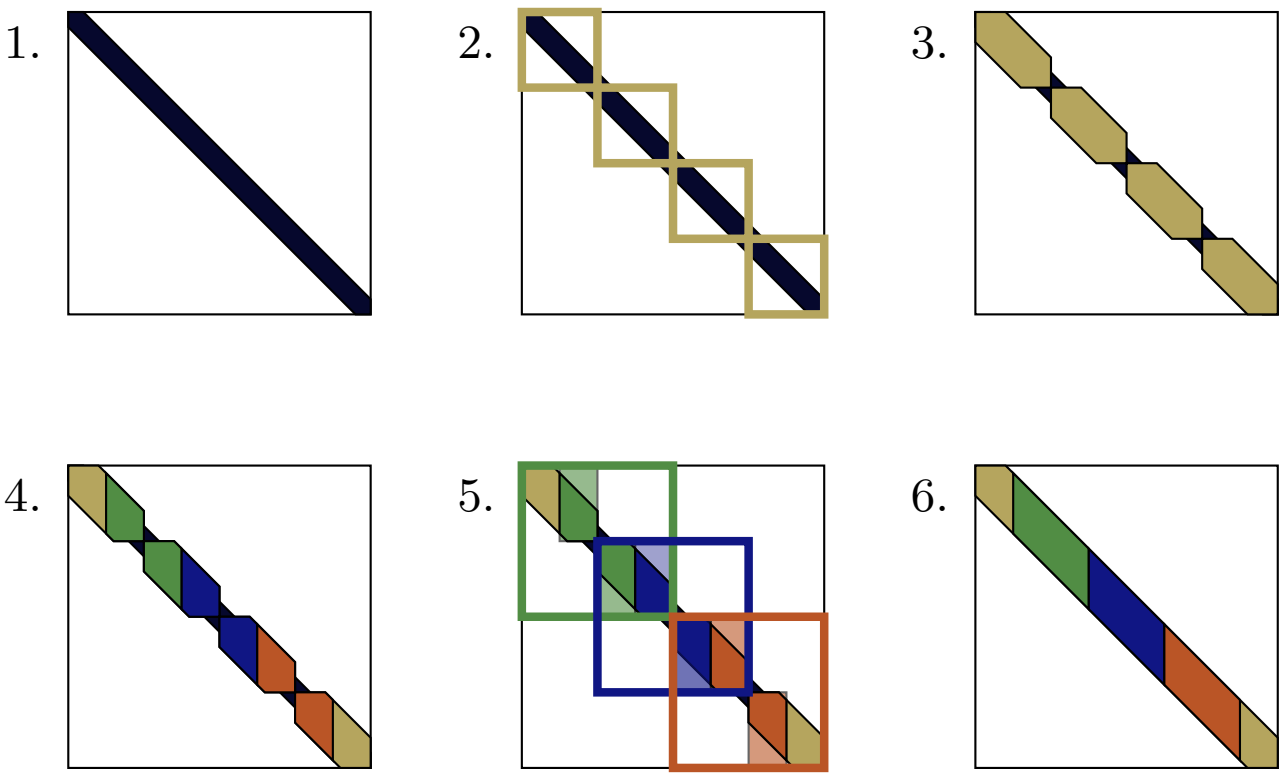
\begin{figure}
    \centering
         \begin{tikzpicture}[scale = 2]
        \draw[] (0,0) rectangle ++(1,1);
        \draw[fill = cband] (0, .95) -- ++(.95, -.95) -- ++(.05,0) -- ++(0, .05)--++(-.95,.95) -- ++(-0.05,0) -- cycle;
        \draw[] (1.5,0) rectangle ++(1,1);
        \draw[fill = cband] (1.5, .95) -- ++(.95, -.95) -- ++(.05,0) -- ++(0, .05)--++(-.95,.95) -- ++(-0.05,0) -- cycle;
 
        \draw[ultra thick, draw = ceigen] foreach \i in {0,.25,.5,.75} {(1.75+\i, 1-\i)rectangle ++(-.25,-.25)};
        \draw[] (3,0) rectangle ++(1,1);
        \draw[fill = cband] (3, .95) -- ++(.95, -.95) -- ++(.05,0) -- ++(0, .05)--++(-.95,.95) -- ++(-0.05,0) -- cycle;
        \draw[fill = ceigen] foreach \i in {0, .25, .5, .75} {(3+\i, .9 - \i) -- ++(.15, -.15) -- ++(.1,0) -- ++(0, .1)--++(-.15,.15) -- ++(-0.1,0) -- cycle};

        \draw[] (0,-1.5) rectangle ++(1,1);
        \draw[fill = cband] (0, -0.55) -- ++(.95, -.95) -- ++(.05,0) -- ++(0, .05)--++(-.95,.95) -- ++(-0.05,0) -- cycle;
        
        \draw[fill = ceigen] foreach \i in {0, .25, .5, .75} {(\i, -.6 - \i) -- ++(.15, -.15) -- ++(.1,0) -- ++(0, .1)--++(-.15,.15) -- ++(-0.1,0) -- cycle};

        \draw[fill = cbox1] (.125, -.525) -- ++(0, -.2) --++(.025,-.025) -- ++(.1,0)-- ++(0,.1) --cycle;
        \draw[fill = cbox1] (.25, -0.75) -- ++(.1, 0) -- ++(0.025, -0.025) -- ++(0,-.2) -- ++(-.125,.125) --cycle ;

        \draw[fill = cbox2] (.375, -.775) -- ++(0, -.2) --++(.025,-.025) -- ++(.1,0)-- ++(0,.1) --cycle;
        \draw[fill = cbox2] (.5, -1) -- ++(.1, 0) -- ++(0.025, -0.025) -- ++(0,-.2) -- ++(-.125,.125) --cycle;

        \draw[fill = cbox3] (.75, -1.25) -- ++(.1, 0) -- ++(0.025, -0.025) -- ++(0,-.2) -- ++(-.125,.125) --cycle ;
        \draw[fill = cbox3] (.625, -1.025) -- ++(0, -.2) --++(.025,-.025) -- ++(.1,0)-- ++(0,.1) --cycle;
        
        \draw[] (1.5,-1.5) rectangle ++(1,1);
        \draw[fill = cband] (1.5, -0.55) -- ++(.95, -.95) -- ++(.05,0) -- ++(0, .05)--++(-.95,.95) -- ++(-0.05,0) -- cycle;
        \draw[fill = ceigen] foreach \i in {0, .25, .5, .75} {(1.5 + \i, -.6 - \i) -- ++(.15, -.15) -- ++(.1,0) -- ++(0, .1)--++(-.15,.15) -- ++(-0.1,0) -- cycle};
        \draw[fill = cbox1, opacity = .6] (1.625, -.5) rectangle ++(.125, -.25);
        \draw[fill = cbox1] (1.625, -.525) -- ++(0, -.2) --++(.025,-.025) -- ++(.1,0)-- ++(0,.1) --cycle;
        \draw[fill = cbox1, opacity = .6] (1.75, -.75) rectangle ++(.125, -.25);
        \draw[fill = cbox1] (1.75, -0.75) -- ++(.1, 0) -- ++(0.025, -0.025) -- ++(0,-.2) -- ++(-.125,.125) --cycle ;
        \draw[fill = cbox2, opacity = .4] (1.875, -.75) rectangle ++(.125, -.25);
        \draw[fill = cbox2] (1.875, -.775) -- ++(0, -.2) --++(.025,-.025) -- ++(.1,0)-- ++(0,.1) --cycle;
        \draw[fill = cbox2] (2, -1) -- ++(.1, 0) -- ++(0.025, -0.025) -- ++(0,-.2) -- ++(-.125,.125) --cycle ;
        \draw[fill = cbox2, opacity = .6] (2, -1) rectangle ++(.125, -.25);

        \draw[fill = cbox3, opacity = .6] (2.125, -1) rectangle ++(.125, -.25);
        \draw[fill = cbox3] (2.125, -1.025) -- ++(0, -.2) --++(.025,-.025) -- ++(.1,0)-- ++(0,.1) --cycle;
        \draw[fill = cbox3, opacity = .6] (2.25, -1.25) rectangle ++(.125, -.25);
        \draw[fill = cbox3] (2.25, -1.25) -- ++(.1, 0) -- ++(0.025, -0.025) -- ++(0,-.2) -- ++(-.125,.125) --cycle ;
        \draw[cbox1, ultra thick] (1.5, -.5) rectangle ++(.5, -.5);
        \draw[cbox2, ultra thick] (1.75, -.75) rectangle ++(.5, -.5);
        \draw[cbox3, ultra thick] (2, -1) rectangle ++(.5, -.5);

        \draw[] (3,-1.5) rectangle ++(1,1);
        \draw[fill = ceigen] (3, -0.6) -- ++(.9, -.9) -- ++(.1,0) -- ++(0, .1)--++(-.9,.9) -- ++(-0.1,0) -- cycle;
        \draw[fill = cbox1] (3.125,-0.525) -- ++(0, -.2) -- ++(.25,-.25) -- ++(0,.2) --cycle;
        \draw[fill = cbox2] (3.375,-0.775) -- ++(0, -.2) -- ++(.25,-.25) -- ++(0,.2) --cycle;
        \draw[fill = cbox3] (3.625,-1.025) -- ++(0, -.2) -- ++(.25,-.25) -- ++(0,.2) --cycle;
        \node at (-.15, .9) {\small 1.};
        \node at (1.35, .9) {\small 2.};
        \node at (2.85, .9) {\small 3.};
        \node at (-.15, -.6) {\small 4.};  
        \node at (1.35, -.6) {\small 5.};  
        \node at (2.85, -.6) {\small 6.};  

    \end{tikzpicture}
    \caption{Depiction of \cref{alg:divide-wo-conquer}. (1): banded matrix with localized eigenvectors. (2): the partitioning into blocks of at least the localization width. (3): eigensolves at each partition. (4): splitting of eigenvectors according the size of their corresponding eigenvalues. (5):  new partitions combine adjacent blocks in the original partition. (6): eigensolves  at the new partitions. }
    \label{fig:alg_image}
\end{figure}

We provide a visual representation of~\cref{alg:divide-wo-conquer} applied to a banded matrix in~\cref{fig:alg_image}. We implement the ``divide'' step in a matrix-free manner using only matrix-matrix products. To do this, we first fix a window size $w$ and partition $\{1,\ldots,n\}$ into contiguous index sets $J_1,\ldots,J_M$, each of size at least $w$. For each $i$, let $n_i = |J_i|$ and define the coordinate embedding matrix
\begin{equation}\label{eq:phase1-blocks}
S_i
=
[\,e_j\,]_{j\in J_i}
\in \R^{n\times n_i},
\end{equation}
where $e_j$ is the $j$th standard basis vector in $\R^n$. Equivalently, if $J_i=\{a_i,\ldots,b_i\}$, then
\[
S_i
=
\begin{bmatrix}
0_{(a_i-1)\times n_i}\\
I_{n_i}\\
0_{(n-b_i)\times n_i}
\end{bmatrix}.
\]

Thus, $AS_i$ consists of the columns of $A$ indexed by $J_i$, and
\[
    H_i := S_i^\top A S_i = A(J_i,J_i).
\]
In the Rayleigh--Ritz implementation, phase one computes an orthogonal
eigendecomposition $H_i=U_i\Lambda_iU_i^\top$, with the eigenvalues in
decreasing order. One may also apply the Ito--Murota rectangular eigensolver~\cite{ItoMurota:2016} directly to the pencil $(AS_i,S_i)$. These local eigenproblems  can  be solved in parallel. Eigenvectors with localization centers  sufficiently far from a block boundary are resolved to high accuracy during this phase.

In the second, or ``unite,'' phase, we combine eigenvectors from
neighboring blocks. For the equal, even-sized blocks in
Algorithm~\ref{alg:divide-wo-conquer}, write $h=w/2$ and split
\[
    U_i=[U_i^L\ U_i^R],\qquad
    U_i^L=U_i(:,1:h),\qquad
    U_i^R=U_i(:,h+1:w).
\]
We can order by eigenvalue as a proxy for index position, which is justified by Lemma~\ref{lem:dwc-ordered-localization} 
for matrices with a decreasing, roughly graded diagonal. At the boundary
between $J_i$ and $J_{i+1}$, we form
\begin{equation}\label{eq:Q0}
Q_i =
[\,S_i U_i^R \;\; S_{i+1} U_{i+1}^L\,],
\qquad i=1,\ldots,M-1,
\end{equation}
and solve the projected eigenvalue problem $Q_i^\top A Q_i y = \theta y$. The endpoint subspaces are
\begin{equation}\label{eq:Qm}
Q_0 = S_1 U_1^L,
\qquad
Q_M = S_M U_M^R.
\end{equation}
All of these projected problems  can again be solved in parallel. Moreover, because the products $AS_i$ were already computed during phase one, the products $AQ_i$ can be assembled from the stored quantities without any additional applications of $A$. Thus, the ``unite'' phase requires only small dense eigensolves and is inexpensive relative to the initial matrix-matrix products.


\begin{algorithm}
\caption{Divide without conquer}
\label{alg:divide-wo-conquer}
\begin{algorithmic}[1]
\Require Symmetric $p$-banded $A\in\mathbb{R}^{n\times n}$
         with $A_{11}\geq\cdots\geq A_{nn}$.
\Require Positive even window size $w$ with $w\mid n$
         and $w\geq 2p$; residual tolerance $\mathrm{tol}\geq0$.

\State $m\gets n/w$, $h\gets w/2$.
\State Define $J_i$ and $S_i$ by \eqref{eq:phase1-blocks}.

\Statex \textit{Phase one: solve the block eigenproblems.}
\For{$i=1,\ldots,m$ \textbf{in parallel}}
    \State $[U_i,\Lambda_i]\gets
        \operatorname{eig}_{\downarrow}(A(J_i,J_i))$.  \Comment{eigenvalues in descending order or \cref{remark:splitting}}
    \State $U_i^{\mathrm L}\gets U_i(:,1:h)$,
           \quad
           $U_i^{\mathrm R}\gets U_i(:,h+1:w)$. \label{eq:li:simple-selection}
\EndFor

\Statex \textit{Phase two: combine neighboring block subspaces.}
\For{$i=0,\ldots,m$ \textbf{in parallel}}
    \State Form $Q_i$ using \eqref{eq:Q0}--\eqref{eq:Qm}.
    \State $Z_i\gets AQ_i$.
    \State $G_i\gets Q_i^\top Z_i$.
    \State $[Y_i,\Theta_i]\gets\operatorname{eig}(G_i)$.
    \State $\widehat V_i\gets Q_iY_i$.
    \State $R_i\gets Z_iY_i-\widehat V_i\Theta_i$.
    \State $\rho_i(k)\gets\|R_i(:,k)\|_2$
           for each column $k$ of $R_i$.
\EndFor

\State $\widehat V\gets
    [\,\widehat V_0\ \cdots\ \widehat V_m\,]$.
\State $\widehat\Lambda\gets
    \operatorname{diag}(\Theta_0,\ldots,\Theta_m)$.
\State $\rho\gets
    [\,\rho_0^\top\ \cdots\ \rho_m^\top\,]^\top$.
\State $\mathrm{residuals\_ok}\gets
    \bigl(\max_{1\leq j\leq n}\rho_j\leq\mathrm{tol}\bigr)$.
\State \Return
    $(\widehat V,\widehat\Lambda)$, $\rho$,
    and $\mathrm{residuals\_ok}$.
\end{algorithmic}
\end{algorithm}

\begin{remark}
    Although the estimate of \cref{eq:window_size_bound} can be quite conservative, we can modify \cref{alg:divide-wo-conquer} even for poor window size estimates. In this case, one can repeat phase 2  until the residual is small enough.
\end{remark}
\begin{remark}\label{remark:splitting}
    The assumption that the eigenvectors be ordered in a decreasing manner so as to allow the splitting in \cref{eq:li:simple-selection} may seem like a strong one. However, we make this assumption to simplify the theory, and in practice, a more general splitting method works. This approach considers for each vector the norm of its first $1:\lfloor w/2 \rfloor$ entries and its $\lfloor w/2\rfloor + 1:w$ entries separately. If a vector's $\lfloor w/2\rfloor + 1:w$ entries are greater than the norm of its $1:\lfloor w/2 \rfloor$ entries then it is assigned to $U_i^R$, all remaining indices are assigned to $U_i^L$. This adjustment allows for the algorithm to work on matrices without ordered eigenvalue, e.g. the post QR iteration matrix in \cref{exp:qr}. 
\end{remark}
\subsection{Correctness of divide-without-conquer}
It is not hard to see, informally, why~\cref{alg:divide-wo-conquer} succeeds. The first phase computes the eigenvectors of each  block $A(J_i, J_i)$. We refer to these as block eigenvectors and extend them to 0 outside of the support $J_i$ when considered as vectors in $\R^n$. Block eigenvectors with nontrivial entries near a  boundary  may require a correction using the adjacent block. Thus, the second phase collects the right-most block eigenvectors of one block and the left-most of the next and solves the eigenvalue problem projected onto their span. 

In this section, we establish the accuracy of~\cref{alg:divide-wo-conquer}. We first show that diagonal grading localizes ordered block eigenvectors
near their corresponding indices. We then bound the errors induced 
by phase two and interpret the output as an exact eigendecomposition of
a nearby symmetric matrix. This yields  bounds on the
returned residuals and eigenvalue errors.

Throughout this section, We use the notation of~\cref{alg:divide-wo-conquer}:
$J_i$ denotes the $i$th block, $S_i$ its coordinate embedding,
$H_i=A(J_i,J_i)$ its principal submatrix, and
$U_i=[U_i^L\ U_i^R]$ its ordered block eigenvector matrix.
The matrices $Q_i$ are the phase-two bases. For even $w$, let $h=w/2$. We write $d_k=A_{kk}$ and define
\begin{equation}
\label{eq:one-sided-row-sum}
    \tau :=
    \max_{1\le k\le n}
    \max\left\{
        \sum_{\ell<k}|A_{k\ell}|,
        \sum_{\ell>k}|A_{k\ell}|
    \right\}.
\end{equation}
The following lemma connects eigenvalue ordering to localization within a block and bounds the tails that are ignored by phase two.

\begin{lemma}
\label{lem:dwc-ordered-localization}
Let $H\in\mathbb R^{w\times w}$ be symmetric and $p$-banded, where
$p\ge1$ and $w=2h\ge2p$. Suppose that its diagonal entries
$a_k=H_{kk}$ satisfy
\[
    a_1\ge\cdots\ge a_w,
    \qquad
    |a_k-a_\ell|\ge\mu|k-\ell|-\eta
    \quad(1\le k,\ell\le w),
\]
for some $\mu>0$ and $\eta\ge0$, and that its one-sided off-diagonal
row sums are bounded by $\tau>0$. Let $H=U\Lambda U^\top$ be an orthogonal eigendecomposition with
eigenvalues in decreasing order, and set
\[
    U^L=U(:,1:h),\qquad U^R=U(:,h+1:w).
\]
Let $C,\beta$ be the constants in
Theorem~\ref{thm:exp_decay}, computed with
$p,\tau,\mu,\eta$. Then, $|U_{kr}|\le Ce^{-\beta|k-r|}$ for $1\le k,r\le w$. Moreover, 
$$\max\left\{
        \|U^L(w-p+1:w,:)\|_2,
        \|U^R(1:p,:)\|_2
    \right\}
    \le
    \frac{C}{1-e^{-2\beta}}e^{-\beta(h-p+1)}.$$
\end{lemma}
\begin{proof}
Write $D=\operatorname{diag}(a_1,\ldots,a_w)$.
Since $H-D$ is symmetric and its absolute row sums are at most $2\tau$, $\|H-D\|_2\le2\tau$. The diagonal entries are decreasing, so Weyl's bound gives $|\lambda_r(H)-a_r|\le2\tau$. \Cref{rem:localization-center}, applied with center $r$,
therefore yields $|U_{kr}|\le Ce^{-\beta|k-r|}$.

We can thus bound the opposite-boundary tails as
\begin{align*}
    \|U^L(w-p+1:w,:)\|_2^2
    &\le \|U^L(w-p+1:w,:)\|_F^2 \\
    &\le C^2
        \sum_{k=w-p+1}^{w}\sum_{r=1}^{h}
        e^{-2\beta(k-r)} \\
    &\le \frac{C^2e^{-2\beta(h-p+1)}}{(1-e^{-2\beta})^2}.
\end{align*}
The same calculation, with $r-k$ in place of $k-r$, bounds
$\|U^R(1:p,:)\|_2^2$. 
\end{proof}

Finally, we can apply these results to bound the residuals and eigenvalue accuracy of the eigenpairs returned by~\cref{alg:divide-wo-conquer}. 

\begin{theorem}[Accuracy of the divide-without-conquer algorithm]
\label{thm:dwc-accuracy}
Let $A\in\mathbb R^{n\times n}$ be symmetric and $p$-banded, where
$p\ge1$. Suppose that its diagonal entries $d_k=A_{kk}$ satisfy
\[
    d_1\ge\cdots\ge d_n,
    \qquad
    |d_k-d_\ell|\ge\mu|k-\ell|-\eta
    \quad(1\le k,\ell\le n),
\]
for some $\mu>0$ and $\eta\ge0$. Define $\tau$ by
\eqref{eq:one-sided-row-sum}, and suppose that $n = mw$, where $w$ is even and $w \geq 2p$. Let $\widehat V=[\widehat v_1,\ldots,\widehat v_n]$ and $\widehat\Lambda
    =\text{diag}(\widehat\lambda_1,\ldots,\widehat\lambda_n)$  be returned by~\cref{alg:divide-wo-conquer}. For $\tau>0$, let $C,\beta$ be the constants in
~\cref{lem:dwc-ordered-localization}, computed with
$p,\tau,\mu,\eta$, and define
\[
    \Delta_w=
    \frac{4\tau C}{1-e^{-2\beta}}
    e^{-\beta(w/2-p+1)}.
\]
If $\tau=0$, set $\Delta_w=0$. Then, $\widehat V$ is orthogonal, and
\begin{equation}
\label{eq:dwc-backward-error}
    \|A\widehat V-\widehat V\widehat\Lambda\|_2
    =
    \|A-\widehat V\widehat\Lambda\widehat V^\top\|_2
    \le\Delta_w.
\end{equation}
In particular, every returned residual satisfies $    \|A\widehat v_j-\widehat\lambda_j\widehat v_j\|_2
    \le\Delta_w$. 
Sorting the returned eigenpairs in decreasing eigenvalue order, we obtain
\begin{equation}
\label{eq:dwc-eigenvalue-error}
    \max_{1\le j\le n}
    |\lambda_j(A)-\widehat\lambda_j|
    \le\Delta_w.
\end{equation}
Thus $\Delta_w\le\mathrm{tol}$ guarantees both residual norms and
eigenvalue errors at most $\mathrm{tol}$.
\end{theorem}

\begin{proof}
If $\tau=0$, then $A$ is diagonal and the algorithm is exact.
Suppose that $\tau>0$, and write $h=w/2$.
We find the symmetric matrix whose eigendecomposition is returned by~\cref{alg:divide-wo-conquer} and bound its difference with $A$ using the
block eigenvectors' boundary tails.

Each  block $H_i$ inherits the bandwidth, diagonal ordering,
grading parameters, and row-sum bound of $A$. Thus, ~\cref{lem:dwc-ordered-localization}  applies  to all
blocks. Define
\[
    \alpha :=
    \max_{1\le i\le m}
    \max\left\{
        \|U_i^L(w-p+1:w,:)\|_2,
        \|U_i^R(1:p,:)\|_2
    \right\}.
\]
The lemma gives
\begin{equation}
\label{eq:boundary-tail-bound}
    \alpha\le
    \frac{C}{1-e^{-2\beta}}e^{-\beta(h-p+1)},
    \qquad
    4\tau\alpha\le\Delta_w.
\end{equation}

 Since the $U_i$ are orthogonal and the  $J_i$
are disjoint, $Q=[Q_0\ Q_1\ \cdots\ Q_m]$ is orthogonal. Phase two computes $G_i=Q_i^\top A Q_i=Y_i\Theta_iY_i^\top$ and $ \widehat V_i=Q_iY_i$, where
 $Y_i$ is orthogonal. Thus, $\widehat V$ is orthogonal, and
the output is an exact eigendecomposition of
\[
    \widetilde A
    :=\widehat V\widehat\Lambda\widehat V^\top
    =\sum_{i=0}^{m}Q_iG_iQ_i^\top.
\]
It remains to bound the difference $\|A-\widetilde A\|$. Define the complementary orthogonal projectors onto invariant subspaces
of $H_i$ as $\Pi_i^L=U_i^L(U_i^L)^\top$ and $\Pi_i^R=U_i^R(U_i^R)^\top$. It follows that the diagonal blocks of $A$ and $\widetilde A$ are exactly the same:
\[
    \widetilde A(J_i,J_i)
    =\Pi_i^L H_i\Pi_i^L+\Pi_i^R H_i\Pi_i^R
    =H_i=A(J_i,J_i). 
\]

For $1\le i<m$, let $E_i=A(J_i,J_{i+1})$.
The phase two problem at this boundary gives $\widetilde A(J_i,J_{i+1})
    =\Pi_i^R E_i\Pi_{i+1}^L$.  Using $\Pi_i^L+\Pi_i^R=I$, the off-diagonal block of the difference $A-\widetilde A$ is
\[
\begin{aligned}
    F_i
    &:=(A-\widetilde A)(J_i,J_{i+1}) \\
    &=E_i-\Pi_i^R E_i\Pi_{i+1}^L \\
    &=(I-\Pi_i^R)E_i
      +\Pi_i^R E_i(I-\Pi_{i+1}^L) \\
    &=\Pi_i^L E_i+\Pi_i^R E_i\Pi_{i+1}^R.
\end{aligned}
\]

By bandedness, $E_i$ is nonzero  only in its last $p$ rows and first $p$ columns.
Its absolute row and column sums are at most $\tau$, so $\|E_i\|_2
    \le\sqrt{\|E_i\|_1\|E_i\|_\infty}
    \le\tau$. Then: 
\[
\begin{aligned}
    \|\Pi_i^L E_i\|_2
    &=\|(U_i^L)^\top E_i\|_2 \\
    &\le
      \|U_i^L(w-p+1:w,:)\|_2\|E_i\|_2
    \le\alpha\tau.
\end{aligned}
\]
Similarly, $\|E_i\Pi_{i+1}^R\|_2\le\alpha\tau$.
Since $\|\Pi_i^R\|_2\le1$, we obtain $\|F_i\|_2\le2\tau\alpha$.

Because $p\le w$, 
$A,\widetilde A$ are both zero in all blocks except the diagonal and the first off-diagonal blocks. Thus $A-\widetilde A$ is symmetric block tridiagonal, with zero
diagonal blocks and off-diagonal blocks $F_i$. For any
$z\in\mathbb R^n$, write $z_i=z(J_i)$. Then
\[
\begin{aligned}
    |z^\top(A-\widetilde A)z|
    &=\left|2\sum_{i=1}^{m-1}z_i^\top F_i z_{i+1}\right| \\
    &\le4\tau\alpha
       \sum_{i=1}^{m-1}\|z_i\|_2\|z_{i+1}\|_2 \\
    &\le4\tau\alpha\|z\|_2^2,
\end{aligned}
\]
where the last inequality uses $2ab\le a^2+b^2$.
By symmetry and \eqref{eq:boundary-tail-bound}, $\|A-\widetilde A\|_2\le4\tau\alpha\le\Delta_w$. We now translate this matrix bound into residual bounds.
Since $\widetilde A=\widehat V\widehat\Lambda\widehat V^\top$, $A\widehat V-\widehat V\widehat\Lambda
    =(A-\widetilde A)\widehat V$.  Right multiplication by the orthogonal matrix $\widehat V$ preserves
the spectral norm, proving \eqref{eq:dwc-backward-error}.
Bounding individual columns gives the asserted residual bounds.

Expanding $\widehat v_j$ in an orthonormal eigenbasis of $A$ also gives
\[
    \min_k|\lambda_k(A)-\widehat\lambda_j|
    \le
    \|A\widehat v_j-\widehat\lambda_j\widehat v_j\|_2
    \le\Delta_w.
\]
To obtain the ordered comparison, rather than proximity to an
unspecified eigenvalue, apply Weyl's bound to $A$ and
$\widetilde A$:
\[
    |\lambda_j(A)-\lambda_j(\widetilde A)|
    \le\|A-\widetilde A\|_2
    \le\Delta_w.
\]
The eigenvalues of $\widetilde A$ are precisely the returned values,
so this proves \eqref{eq:dwc-eigenvalue-error}.
\end{proof}
We conclude the section with a few remarks about the main result.
\begin{remark}
An arbitrarily short final block need not satisfy a bound based on the
nominal half-width $h$. One may merge a short remainder with the preceding
block. More generally, the proof applies with
$h_{\min}=\min_i\lfloor |J_i|/2\rfloor$ in place of $h$, provided
$h_{\min}\geq p$, and with the corresponding left/right splits.
When $n<w$, simply solve the full problem in one block.
\end{remark}
\begin{remark}
The bound \cref{eq:dwc-backward-error} shows that the output of \cref{alg:divide-wo-conquer} is the exact solution of $\widetilde A$, which is $\Delta_w$-close to $A$. That is, the backward error is bounded by $\Delta_w$, which can be controlled by tuning $w$. If $\Delta_w$ is sufficiently small, the output is a backward stable solution. This does not mean the algorithm is backward stable, as such a result would need to account for how roundoff errors affect the algorithm; the analysis here assumes exact arithmetic. Nonetheless, we believe that the algorithm is backward stable, given the individual operations are. 
\end{remark}
\begin{remark}
    The theorem above establishes the same bound on the accuracy of the computed eigenvalues and residuals. The computed eigenvalues (which are Ritz values) are usually more accurate than these bound suggest, being on the order of the residual \emph{squared} \cite[Ch.~11]{parlettsym}, \cite{haas2026sharp}. 
\end{remark}

\subsection{Computational Complexity And Parallelization}
To determine the computational complexity of \cref{alg:divide-wo-conquer} we consider the cost of the two passes through the matrix. In the first pass, the only cost is solving the $n/w$ eigenproblems of dimension $w \times w$, which is $\mathcal{O}(n w^2)$. For the second pass, we need to consider the costs
of multiplication and solving the eigenproblems.
$U_i^R$ and $U_{i+1}^L$ contain $w/2$ vectors each, and the
columns of $Q_i$ are already orthonormal, so no additional
orthogonalization is needed. Next, forming the $w \times w$ matrix
$G_i=Q_i^\top A Q_i$ using the $2w \times 2w$ matrix
$A(J_i \cup J_{i+1}, J_i \cup J_{i+1})$ costs $O(w^3)$.
Finally, solving the eigenproblem for each of the $w \times w$
matrices $G_i$ costs $O(w^3)$. Forming the returned eigenvectors
and residuals also costs $O(w^3)$ per problem when their block
support and the banded structure of $A$ are used.
Performing the unite procedure for each of the $n/w-1$ adjacent
block pairs, together with the two endpoint problems of dimension
$w/2$, means that the total cost of the second pass is $O(nw^2)$.
Totaling the first and second passes means that the total complexity
of~\cref{alg:divide-wo-conquer} is $O(nw^2)$.
When the localization is sufficiently strong so that the window size $w=O(1)$, the algorithm is linear time in the matrix dimension $O(n)$. Furthermore, when a small number $(\ell<n)$ of eigenpairs are sought (say, the smallest), one can deal only with blocks whose diagonal entries are the smallest, resulting in $O(\ell w^2)$ complexity.

Parallelizing this procedure is also relatively simple. If we assume that we have a number of nodes equal to the number of partitions then we can place the $2w \times 2w$ block matrix corresponding to the partitions corresponding the $i^\text{th}$ and $(i-1)^\text{th}$ partitions at each node. Then the first stage is embarrassingly parallel followed by a communication of a $w \times w/2$ matrix, which is then followed by another embarrassingly parallel computation. We include a basic parallel implementation for the user's reference in \url{github.com/nathanielpritchard/divide-without-conquer}. 

\section{Experiments} \label{sec:exp}

To confirm the proposed theory and verify the performance of the proposed algorithm, we perform five experiments. The first experiment aims to examine the effect of the window size, $w$ in \cref{alg:divide-wo-conquer}, on the accuracy of the eigenvalues and eigenvectors. In the second experiment, we verify the $\mathcal{O}(n)$ computational complexity of the algorithm by solving eigenvalue problems for matrices of increasing dimensions but fixed localization width. After verifying the scaling of \cref{alg:divide-wo-conquer}, our third experiment considers the problem of window size estimation. To do this, we compare the true localization width against the width estimated using \cref{eq:window_size_bound} on matrices by varying the magnitude of the grading factors and the off-diagonal entries. After these first three experiments aimed at confirming some of the theory, we turn our attention to some potential benefits of the algorithm. First, we demonstrate the scalability of \cref{alg:divide-wo-conquer} by finding all the eigenvalues of a 2,000,000 by 2,000,000 matrix. Second, we consider a random symmetric matrix and demonstrate how the QR algorithm localizes the eigenvectors. We then show how \cref{alg:divide-wo-conquer} recovers those localized vectors.

\subsection{The effect of window size}
In our first experiment, we examine the effect of the window size on the accuracy of the eigenvalues and eigenvectors produced by \cref{alg:divide-wo-conquer}. To do this, we consider computing the eigenvalues and vectors on a 2,000 by 2,000 matrix with all ones on the off-diagonal, a bandwidth of 10, and a unit grading on the diagonal (diagonal entries ordered from $\{2000, \dots, 1\}$).  This results in a matrix where the widest localization of the eigenvectors, if we consider a non-zero element to be anything above $1 \times 10^{-10}$, is 229.  After generating this matrix, we apply \cref{alg:divide-wo-conquer} using window sizes $\{50, 100, 200, 300\}$.

\begin{figure}[h]
    \centering
    \begin{tikzpicture}[scale = \boxplotscale]
    \newcommand{\matname}{bayer01}
    \newcommand{\Matname}{\textsc{Ones} }
    \pgfplotstableread[col sep=comma]{./csvs/ones_2000_1_196.csv}\data
    \begin{axis}[
        name = axis1,
        ylabel = {$\|A\hat v - \hat \lambda_i \hat v\|_2 / |\hat \lambda_i|$},
        xlabel = {Eigenvalue},
        title = {Relative Residual},
        ymode = log,
        ymajorgrids,
        legend pos = south east,
        scale only axis,
        xlabel near ticks,
        ylabel near ticks,
        ]
        \addplot[50_line]table[x = eig_val, y expr = \thisrow{res_50} ]\data;
        \addplot[100_line]table[x = eig_val, y expr = \thisrow{res_100} ]\data;
        \addplot[200_line]table[x = eig_val, y expr = \thisrow{res_200} ]\data;
        \addplot[300_line]table[x = eig_val, y expr = \thisrow{res_300}]\data;
    \end{axis}
    
    \begin{axis}[
        name = axis2,
        at={(axis1.outer north east)},
        anchor=outer north west,
        ylabel = {$|\lambda_i- \hat{\lambda}_i| / \lambda_i$},
        xlabel = {Eigenvalue},
        title = {Eigenvalue Error},
        ymode = log,
        ymajorgrids,
        legend pos = north east,
        scale only axis,
        xlabel near ticks,
        ylabel near ticks,
        legend style={font=\scriptsize} 
        ]
        \addplot[50_line]table[x = eig_val, y = errs_50]\data;
        \addplot[100_line]table[x = eig_val, y = errs_100]\data;
        \addplot[200_line]table[x = eig_val, y = errs_200]\data;
        \addplot[300_line]table[x = eig_val, y = errs_300]\data;
        \legend{50, 100, 200, 300};
    \end{axis}

    \begin{axis}[
        name = axis3,
        at={(axis1.outer south east)},
        anchor = {outer north},
        ylabel = {$\arccos(\langle v_i,\hat{v}_i  \rangle ) / (\|v_i\|_2 \|\hat{v}_i\|_2)$},
        xlabel = {Eigenvalue},
        title = {Eigenvector Error},
        ymode = log,
        ymajorgrids,
        legend pos = south east,
        scale only axis,
        xlabel near ticks,
        ylabel near ticks,
        ]
        \addplot[50_line]table[x = eig_val, y expr = \thisrow{angs_50} / 57.19]\data;
        \addplot[100_line]table[x = eig_val, y expr = \thisrow{angs_100} / 57.19]\data;
        \addplot[200_line]table[x = eig_val, y expr = \thisrow{angs_200} / 57.19 ]\data;
        \addplot[300_line]table[x = eig_val, y expr = \thisrow{angs_300} / 57.19]\data;
    \end{axis}
\end{tikzpicture}
    \caption{Error results for \cref{alg:divide-wo-conquer} applied to a banded matrix with bandwidth 10, all ones on the off-diagonal, and a unit grading at window sizes $\{50, 100, 200, 300\}$.Top left plot displays the relative residual error, $\|A\hat v_i - \lambda_i \hat v_i\|_2 / |\lambda_i|$, the right plots displays the eigenvalue error, and the bottom plot displays the eigenvector error, defined to be $\arccos{(\langle v_i, \hat v_i\rangle )} / (\|v_i\|_2\|\hat v_i\|_2)$.}
    \label{fig:window-size-effect}
\end{figure}
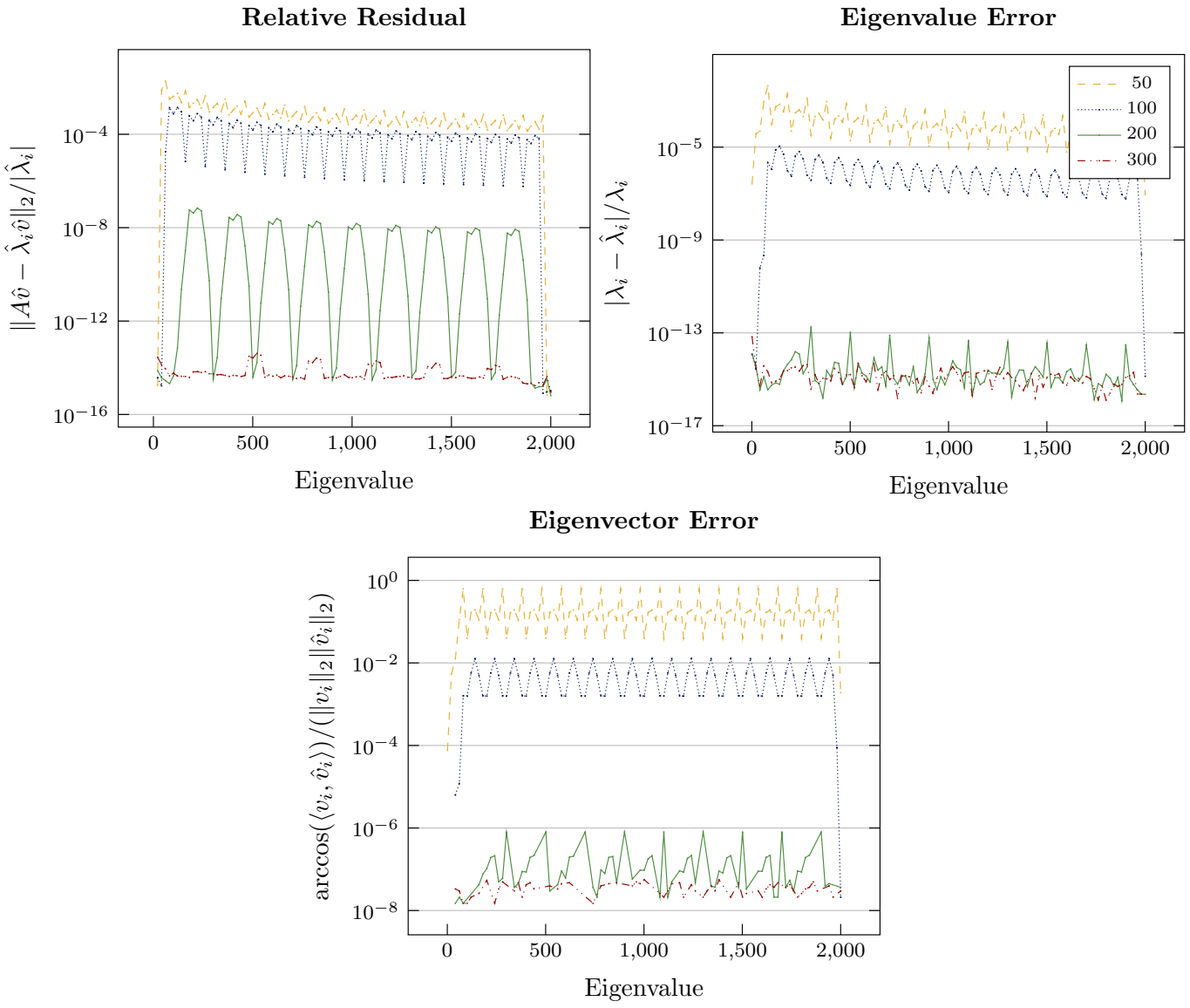

The results of this experiment can be seen in \cref{fig:window-size-effect}. In \cref{fig:window-size-effect} we display the relative residual, $\|Av_i - \lambda_i \hat v_i\|_2 / |\lambda_i|$, relative eigenvalue error, and eigenvector error,  $\arccos{(\langle v_i, \hat v_i\rangle )} / (\|v_i\|_2\|\hat v_i\|_2)$, at each window size. We can first note that when the window size is substantially below the true localization width of 229,  \cref{alg:divide-wo-conquer} performs poorly in terms of the relative residual, relative eigenvalue, and eigenvector errors. As the window size gets close to the true window size, we see that we achieve a relative eigenvalue error of $\mathcal{O}(10^{-14})$ and a eigenvector error of $\mathcal{O}(10^{-6})$ for window size 200. Interestingly, for the larger window size, 300,  we do not see substantial improvement in either of these errors. However, there is a substantial improvement in the relative residual at a window size of 300. 

\subsection{The effect of scaling}
\begin{figure}[h]
    \centering
    \begin{tikzpicture}[scale = .7]
    \newcommand{\matname}{bayer01}
    \newcommand{\Matname}{\textsc{Ones} }
    \pgfplotstableread[col sep=comma]{./csvs/timing_4_4_linear100k.csv}\data
    \begin{axis}[
        name = axis1,
        ylabel = {Time (Seconds)},
        xlabel = {Dimension},
        title = {Scaling for Localization width 50},
        ymode = log,
        xmode = log,
        ymajorgrids,
        legend pos = north west,
        scale only axis,
        xlabel near ticks,
        ylabel near ticks,
        ]
        \addplot[bs100_line]table[x = n, y = timing]\data;
        \addplot[bs50_line]table[x = n, y = full]\data;
        \addplot[domain=400:102400, cILU, thick] {0.0001 * x + 0.01};
         \node[anchor=south west, color = cILU, font=\small, inner sep=2pt] 
            at (axis cs:10000, 2) {$\mathcal{O}(n)$ };
        \legend{\cref{alg:divide-wo-conquer}, \texttt{eig}};
    \end{axis}
\end{tikzpicture}
    \caption{ \Cref{alg:divide-wo-conquer} applied to to matrices with bandwidth 4 of sizes  $\{400, 800, 1600, 3200, 6400, 12800, 25600, 51200, 102400\}$, off diagonal terms of all ones, and a linear  grading of 4. The plot displays the mean runtime of 100 trials at each matrix size.}
    \label{fig:scaling}
\end{figure}
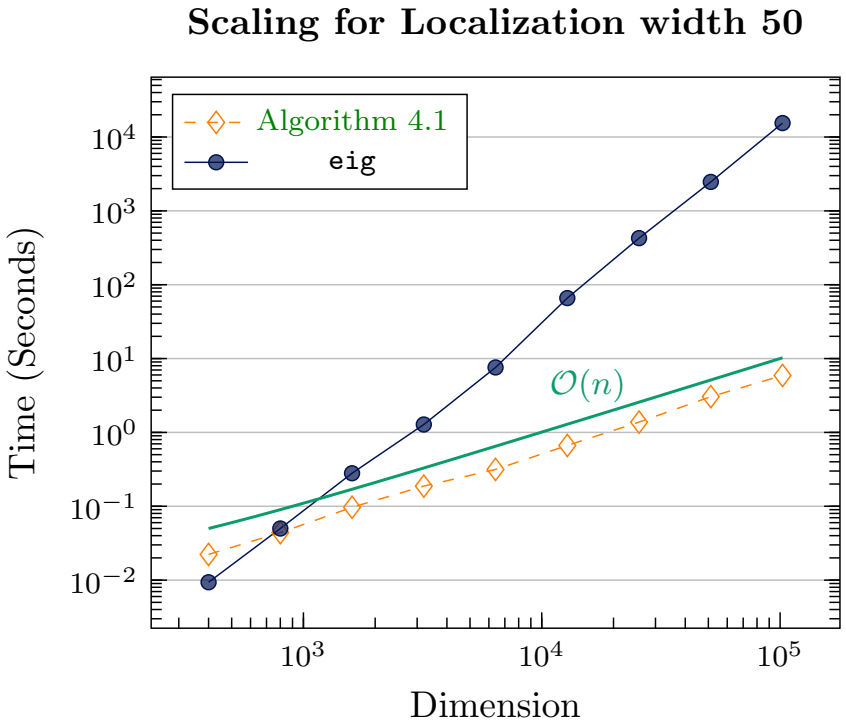

One may be dubious of the claim that \cref{alg:divide-wo-conquer} is an $\mathcal{O}(n)$ algorithm; thus, for our next experiment, we confirm this this scaling occurs in practice with practically beneficial constants. To test this claim, we consider a banded matrix with a bandwidth of 4, off diagonal terms that are all ones, and a difference between subsequent entries along the diagonal of 4. Then we consider matrices of sizes, \{400, 800, 1600, 3200, 6400, 12800, 25600, 51200, 102400\}, with a window size of of 50. For each of these sizes, we run \cref{alg:divide-wo-conquer} 100 times and consider the mean run time on a 48 core, 2.6/4.0 GHz  Intel(R) Xeon(R) Gold 6442Y CPU with 2 TB of memory. The results of this experiment for \cref{alg:divide-wo-conquer} and the results using Matlab's \texttt{eig} function are displayed in \cref{fig:scaling}. For all of these matrices, the maximum error in the eigenvalues compared to those produced by \texttt{eig} was $6.92\times 10^{-13}$ and the maximum eigenvector error was $1.98 \times 10^{-7}$.
This plot clearly shows a linear scaling of \cref{alg:divide-wo-conquer}. Further, it shows that some speed benefits can be found  over \texttt{eig} beginning at matrices of size 800. After that point, the difference in scaling between the two methods results in a 2,141 times speed-up over \texttt{eig}, with  \cref{alg:divide-wo-conquer} taking about 7 seconds to solve a $102,400 \times 102,400$ dimensional matrix and \texttt{eig} taking about 15,000 seconds to solve the same problem.
\subsection{Examining window size bound}
\begin{figure}[h]
    \centering
    \begin{tikzpicture}[scale = \boxplotscale]
    \newcommand{\matname}{bayer01}
    \newcommand{\Matname}{\textsc{Ones} }
    \pgfplotstableread[col sep=comma]{./csvs/bound_estimates/bound_est_0.5_0.5_20.csv}\datao
    \pgfplotstableread[col sep=comma]{./csvs/bound_estimates/bound_est_0.5_2_20.csv}\datat
    \pgfplotstableread[col sep=comma]{./csvs/bound_estimates/bound_est_0.5_8_20.csv}\datath
    \pgfplotstableread[col sep=comma]{./csvs/bound_estimates/bound_est_2_0.5_20.csv}\dataf
    \pgfplotstableread[col sep=comma]{./csvs/bound_estimates/bound_est_2_2_20.csv}\datafi
    \pgfplotstableread[col sep=comma]{./csvs/bound_estimates/bound_est_2_8_20.csv}\datas
    \pgfplotstableread[col sep=comma]{./csvs/bound_estimates/bound_est_8_0.5_20.csv}\datase
    \pgfplotstableread[col sep=comma]{./csvs/bound_estimates/bound_est_8_2_20.csv}\datae
    \pgfplotstableread[col sep=comma]{./csvs/bound_estimates/bound_est_8_8_20.csv}\datan
   \begin{axis}[
    name = axis1,
    height = .3 \textwidth,
    width = .3 \textwidth,
    ytick style={align=center, text width=2.5cm},
    ylabel = {Window Size},
    title = {Off Diag = 0.5},
    ymajorgrids,
    xmode = log,
    scale only axis,
    xlabel near ticks,
    ylabel near ticks,
    ymin = 0,
    ymax = 4000,
    ytick = {200, 800, ..., 4000},
    legend to name = bottomlegend,
    legend columns = 3,
]

    \addplot[flex_line] table[x = thr, y = f_vals] \datao;
    \addlegendentry{Estimated Window}

    \addplot[true_line] table[x = thr, y = true_vals] \datao;
    \addlegendentry{True Window}
\end{axis}
    \begin{axis}[
        name = axis2,
        at={(axis1.outer east)},
        anchor = {outer west},
        height = .3 \textwidth,
        width = .3 \textwidth,
        title = {Off Diag = 2},
        ymajorgrids,
        xmode = log,
        legend pos = south east,
        scale only axis,
        xlabel near ticks,
        ylabel near ticks,
        ymin = 0,
        ymax = 4000,
        ytick = {200, 800, ..., 4000}
        ]
        \addplot[flex_line]table[x = thr, y = f_vals]\datat;
        \addplot[true_line]table[x = thr, y = true_vals]\datat;
    \end{axis}
    \begin{axis}[
        name = axis3,
        at={(axis2.outer east)},
        anchor = {outer west},
        height = .3 \textwidth,
        width = .3 \textwidth,
        title = {Off Diag = 8},
        ymajorgrids,
        xmode = log,
        legend pos = south east,
        scale only axis,
        xlabel near ticks,
        ylabel near ticks,
        ymin = 0,
        ymax = 4000,
        ytick = {200, 800, ..., 4000},
        extra description/.code={
        \node[rotate=-90, anchor=south] at (axis description cs:1.08,0.5) {\textbf{Grad Fact = .5}};
        },
        ]
        \addplot[flex_line]table[x = thr, y = f_vals]\datath;
        \addplot[true_line]table[x = thr, y = true_vals]\datath;
    \end{axis}
    \begin{axis}[
        name = axis4,
        at={(axis1.outer south)},
        anchor = {outer north},
        height = .3 \textwidth,
        width = .3 \textwidth,
        ylabel = {Window Size},
        ymajorgrids,
        xmode = log,
        legend pos = south east,
        scale only axis,
        xlabel near ticks,
        ylabel near ticks,
        ymin = 0,
        ymax = 4000,
        ytick = {200, 800, ..., 4000}
        ]
        \addplot[flex_line]table[x = thr, y = f_vals]\dataf;
        \addplot[true_line]table[x = thr, y = true_vals]\dataf;
    \end{axis}
    \begin{axis}[
        name = axis5,
        at={(axis2.outer south)},
        anchor = {outer north},
        height = .3 \textwidth,
        width = .3 \textwidth,
        ymajorgrids,
        xmode = log,
        legend pos = south east,
        scale only axis,
        xlabel near ticks,
        ylabel near ticks,
        ymin = 0,
        ymax = 4000,
        ytick = {200, 800, ..., 4000}
        ]
        \addplot[flex_line]table[x = thr, y = f_vals]\datafi;
        \addplot[true_line]table[x = thr, y = true_vals]\datafi;
    \end{axis}
    \begin{axis}[
        name = axis6,
        at={(axis3.outer south)},
        anchor = {outer north},
        height = .3 \textwidth,
        width = .3 \textwidth,
        ymajorgrids,
        xmode = log,
        legend pos = south east,
        scale only axis,
        xlabel near ticks,
        ylabel near ticks,
        ymin = 0,
        ymax = 4000,
        ytick = {200, 800, ..., 4000},
        extra description/.code={
        \node[rotate=-90, anchor=south] at (axis description cs:1.08,0.5) {\textbf{Grad Fact = 2}};
        },
        ]
        \addplot[flex_line]table[x = thr, y = f_vals]\datas;
        \addplot[true_line]table[x = thr, y = true_vals]\datas;
    \end{axis}
      \begin{axis}[
        name = axis7,
        at={(axis4.outer south)},
        anchor = {outer north},
        height = .3 \textwidth,
        width = .3 \textwidth,
        ylabel = {Window Size},
        xlabel = {Threshold},
        ymajorgrids,
        xmode = log,
        legend pos = south east,
        scale only axis,
        xlabel near ticks,
        ylabel near ticks,
        ymin = 0,
        ymax = 4000,
        ytick = {200, 800, ..., 4000}
        ]
        \addplot[flex_line]table[x = thr, y = f_vals]\datase;
        \addplot[true_line]table[x = thr, y = true_vals]\datase;
    \end{axis}
      \begin{axis}[
        name = axis8,
        at={(axis5.outer south)},
        anchor = {outer north},
        height = .3 \textwidth,
        width = .3 \textwidth,
        xlabel = {Threshold},
        ymajorgrids,
        xmode = log,
        legend pos = south east,
        scale only axis,
        xlabel near ticks,
        ylabel near ticks,
        ymin = 0,
        ymax = 4000,
        ytick = {200, 800, ..., 4000}
        ]
        \addplot[flex_line]table[x = thr, y = f_vals]\datae;
        \addplot[true_line]table[x = thr, y = true_vals]\datae;
    \end{axis}
      \begin{axis}[
        name = axis9,
        at={(axis6.outer south)},
        anchor = {outer north},
        height = .3 \textwidth,
        width = .3 \textwidth,
        xlabel = {Threshold},
        ymajorgrids,
        xmode = log,
        legend pos = south east,
        scale only axis,
        xlabel near ticks,
        ylabel near ticks,
        ymin = 0,
        ymax = 4000,
        ytick = {200, 800, ..., 4000},
        extra description/.code={
        \node[rotate=-90, anchor=south] at (axis description cs:1.08,0.5) {\textbf{Grad Fact = 8}};
        },
        ]
        \addplot[flex_line]table[x = thr, y = f_vals]\datan;
        \addplot[true_line]table[x = thr, y = true_vals]\datan;
    \end{axis}
\node[anchor=north, yshift=-3em] at ($(axis7.south west)!0.5!(axis9.south east)$)
{\pgfplotslegendfromname{bottomlegend}};
\end{tikzpicture}
    \caption{Plot of performance of the bound in \cref{eq:window_size_bound} on a 2,000 by 2,000 matrix with a bandwidth of 40. The off diagonal elements consider in the comparison are $\{0.5, 2, 8\}$, the grading factors considered in the comparison are $\{0.5, 2, 8\}$ and the thresholds considered are $\{10^{-3}, 10^{-5}, 10^{-7}, 10^{-9}, 10^{-11}\}$. The blue line shows the estimated localization width from \cref{eq:window_size_bound} and the orange line shows the true localization width. It should be noted that in the case where the Off Diag = 8 and the Grad Fact = .5, the estimated window is so large that it is not displayed in the plot.}
    \label{fig:sd}
\end{figure}
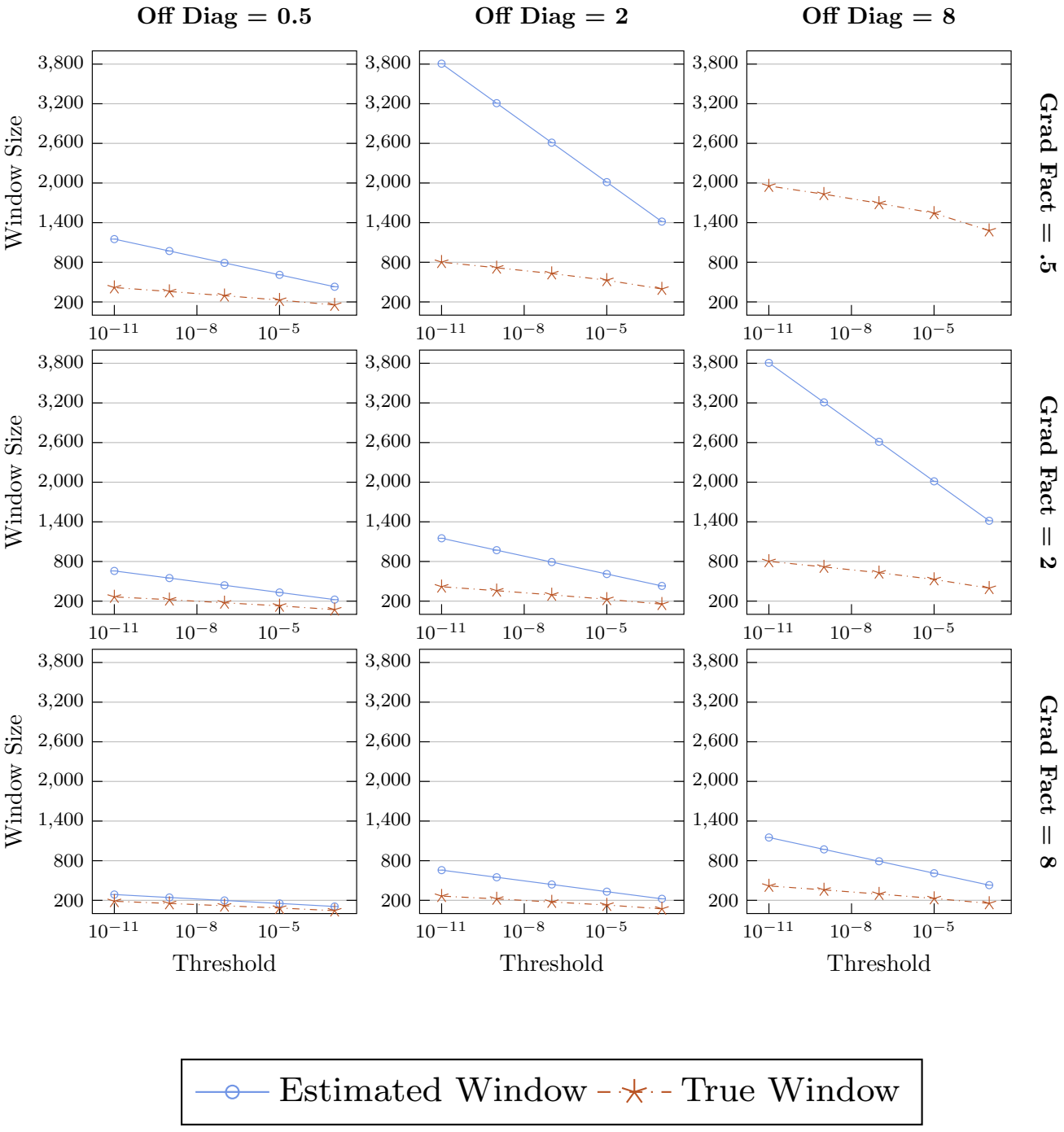

The window size estimate derived in \cref{eq:window_size_bound} depends on the underlying bandwidth, the non zero cutoff ($\epsilon$), the grading factor, and the maximum of the off diagonal terms. \Cref{eq:window_size_bound} has a clear linear dependence on the bandwidth, but nonlinear dependencies on the other three factors. To understand the impact of the nonlinear factors, we run an experiment on a 2,000 by 2,000 banded matrix with bandwidth of 40 and vary the off diagonal elements, grading of the matrix, and the non-zero threshold. Specifically, we compare the bound's predicted window size to the true window size for all combinations of off diagonal elements in $\{0.5, 2, 8\}$, grading factors in $\{0.5, 2, 8\}$, and non-zero thresholds of $\{10^{-3}, 10^{-5}, 10^{-7}, 10^{-9}, 10^{-11}\}$. We display the results in \cref{fig:sd}.  
Looking at this figure, it is clear that the bound perform reasonably in scenarios where the true window size is close to the bandwidth such as when the off diagonal elements are smaller than one and the grading is large (see off diagonal = 0.5 and Grad Fact = 8 plot). We also see that the dependency on the non-zero threshold results in the bound have a steeper slope of than that of the true dependency. Thus, when we have strong localization of the eigenvectors we can accurately predict the width, but when the localization weakens, \cref{eq:window_size_bound} does a worse job of estimating the true window sizes. In the widest window size example (Off Diag = 8 and Grad Fact = 0.5), the estimated bound does not even appear on the plot. Thus,  while our bound has some utility, further research is needed to find better ways of estimating  localization width. One potential avenue can be using the tighter Gershgorin bounds developed in \cite{chandler-wilde2026gershgorintype}.

\subsection{Large scale experiment}
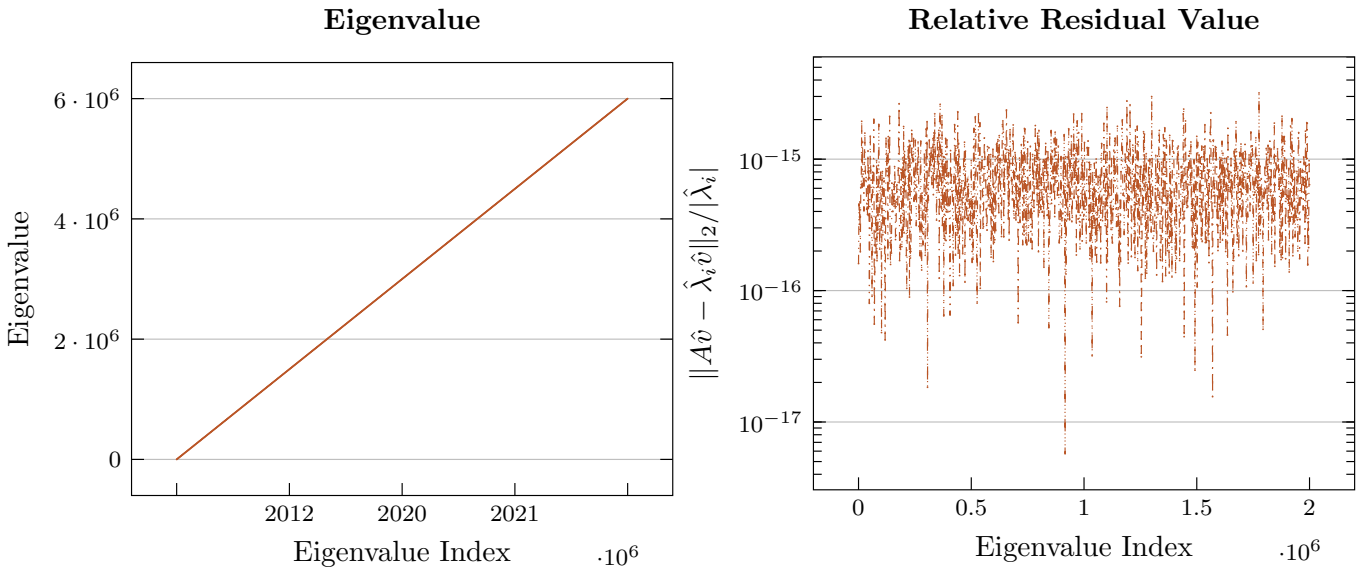
\begin{figure}[h]
    \centering
    \begin{tikzpicture}[scale = \boxplotscale]
    \newcommand{\matname}{bayer01}
    \newcommand{\Matname}{\textsc{Ones} }
    \pgfplotstableread[col sep=comma]{./csvs/big_mat_res.csv}\data
    \begin{axis}[
        name = axis1,
        ylabel = {Eigenvalue},
        xlabel = {Eigenvalue Index},
        title = {Eigenvalue},
        xticklabels={0, , 2012, 2020, 2021},
        ymajorgrids,
        legend pos = south east,
        scale only axis,
        xlabel near ticks,
        ylabel near ticks,
        ]
        \addplot[bs5_line]table[x = index, y = value]\data;
    \end{axis}
    
    \begin{axis}[
        name = axis2,
        at={(axis1.outer north east)},
        anchor=outer north west,
        ylabel = {$\|A\hat v - \hat \lambda_i \hat v\|_2 / |\hat \lambda_i|$},
        xlabel = {Eigenvalue Index},
        title = {Relative Residual Value},
        ymode = log,
        ymajorgrids,
        legend pos = north east,
        scale only axis,
        xlabel near ticks,
        ylabel near ticks,
        legend style={font=\scriptsize} 
        ]
        \addplot[bs5_line]table[x = index, y = rel_res]\data;
    \end{axis}
\end{tikzpicture}
    \caption{Every 10th eigenvalue of a 2,000,000 by 2,000,000 matrix with a bandwidth of 3 a linear decay of the diagonal of 3 and off diagonal terms equal to 1 resulting in a window size of 100. A single run of this experiment took 173.91 seconds.}
    \label{fig:le}
\end{figure}

With our understanding of the algorithm's performance relative to the theory, we now demonstrate the capabilities of \cref{alg:divide-wo-conquer} on a large banded matrix. To do this, we consider a 2,000,000 by 2,000,000 banded matrix with a bandwidth of 3, all ones on the off diagonal, and a linear decay of the diagonal with a slope of 3, stored as a sparse matrix. For this matrix, we estimate all the eigenvalues and vectors using a window size of 70. The experiment was run on an 8 core, 2023 Macbook Pro with 16 GB of memory. The eigenvalues and residual values are displayed in \cref{fig:le}. 

The eigenvalues are computed in 173.91 seconds with \cref{alg:divide-wo-conquer}. Due to the scale of the problem, we  display the relative residuals for each eigenvalue, $\|A\hat v - \hat \lambda_i \hat v\|_2 / |\hat \lambda_i|$. Comparing the relative residual in the computation to those in \cref{fig:window-size-effect} we can be  confident that values are computed to $10^{-12}$ accuracy and the vectors are computed to at least $10^{-6}$ accuracy. 
\subsection{QR algorithm} \label{exp:qr}
For our final experiment, we apply \cref{alg:divide-wo-conquer} to a banded matrix after a few iterations of the QR algorithm. This is based on a curious empirical observation. Consider the QR iterations (for simplicity, without shifts): 
\[
A_0 = A, \qquad 
A_{k} = Q_kR_k, \qquad A_{k+1}=R_kQ_k. 
\]
After QR iterations on a symmetric $A$, the matrix $A_k$ tends to have localized eigenvectors. This is perhaps unsurprising in the limit as $k\rightarrow \infty$, as  generically, $A_k$ tends to a diagonal matrix with entries  in decreasing order, but the phenomenon is observed long before $A_k$ is close to diagonal. Some justification can be given via a classical analysis of QR~\cite[Sec.~8.31]{wilkinson:1965}, and the observation that $A_k$ tends to be graded and approximately banded for sufficiently large $k$. 
This is also related to the idea of aggressive early deflation~\cite{braman_multi2}. We begin with a banded matrix, as  QR iterates preserve its structure, and we can apply our theory once $A_k$ becomes graded.

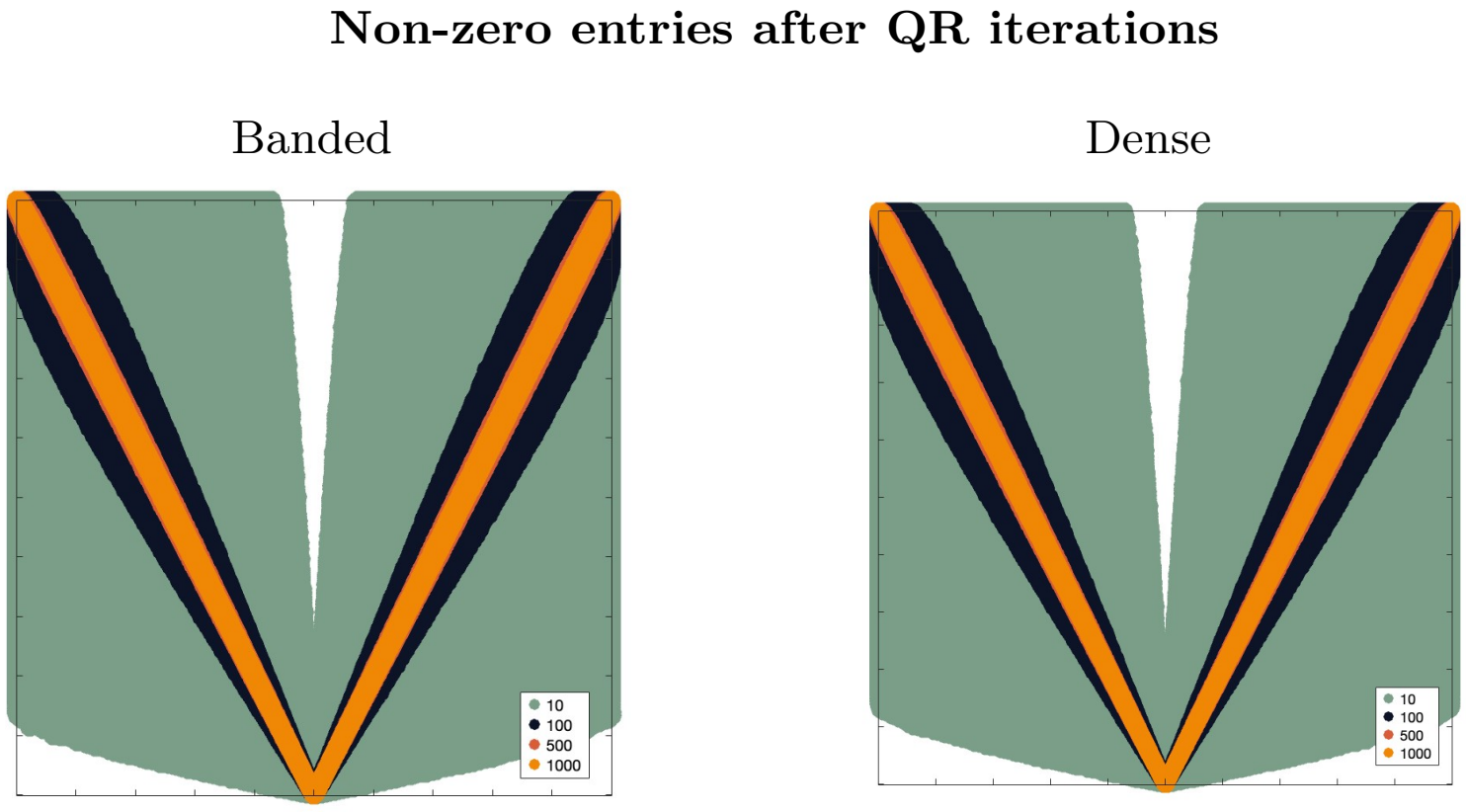
\begin{figure}[H]
    \centering
    \begin{tikzpicture}
        \node at (-.2,0) {\includegraphics[width=0.5\linewidth]{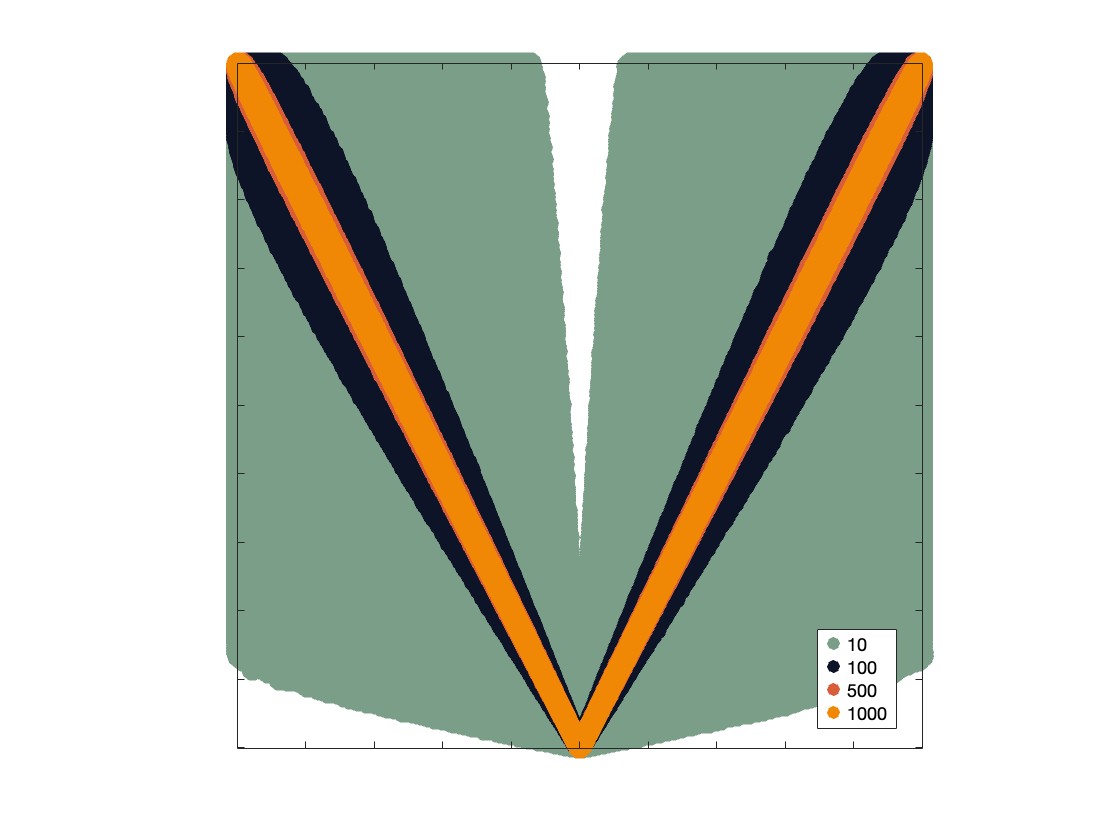}};
         \node at  (3.0, 3.2) {\small \textbf{Non-zero entries after QR iterations}};
         \node at (-.1, 2.5) {\small Banded};
         \node at (5.5,0) {\includegraphics[width=0.5\linewidth]{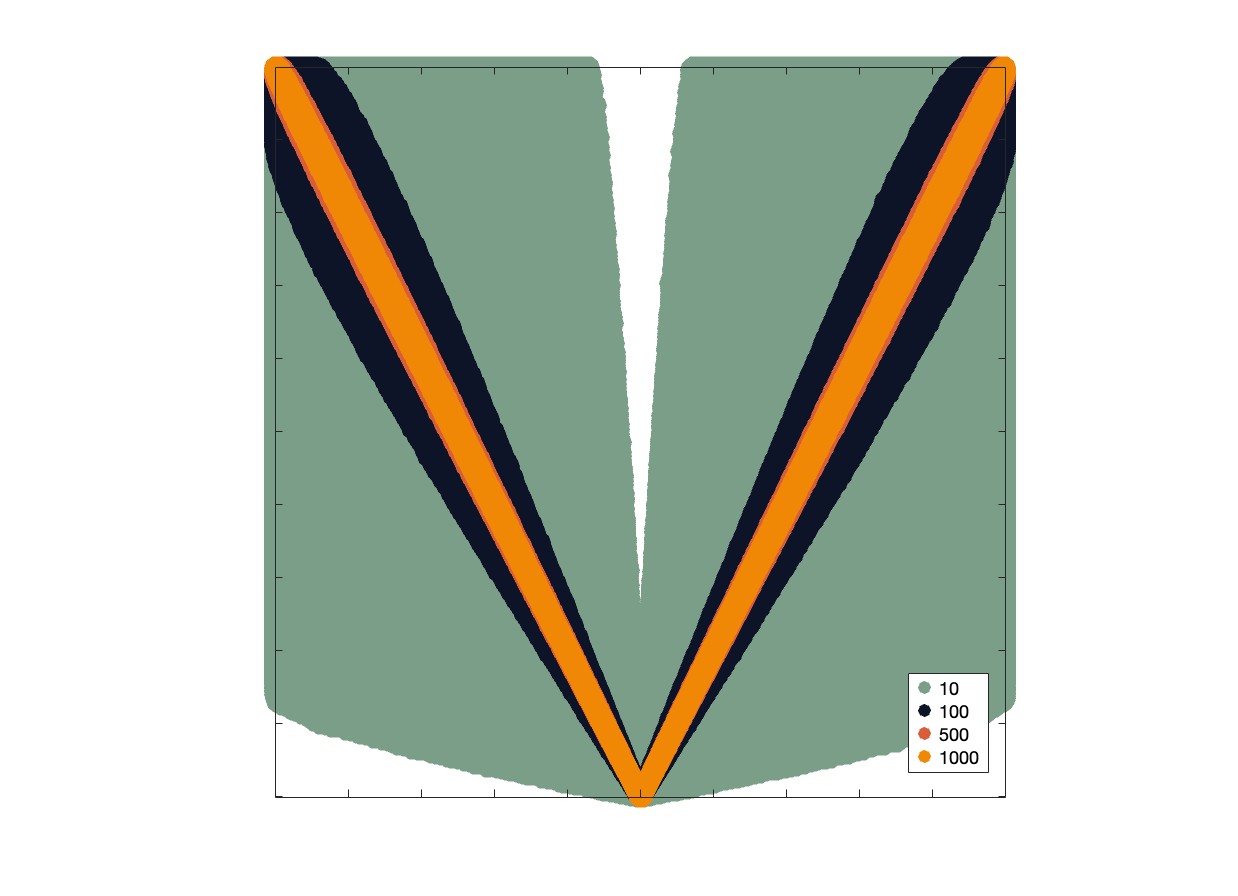}};
         \node at (5.5, 2.5) {\small Dense};
    \end{tikzpicture}
   
    \caption{The entry-wise visualization of the eigenvector matrices of a banded (left) and dense (right) 5000 by 5000 matrix after {10, 100, 500, 1000} qr iterations. Entries are colored if they are non-zero entries (classified as non-zero when $|v_{ij}| > 10^{-10}$). 
    Note that the localization is stronger near the middle; this reflects the faster rate of convergence at the bottom (corresponding to the smallest magnitude eigenvalues) during the QR iterations; note that the x-axis corresponds to the index in descending order of the eigenvalues, so the middle ones are the smallest in magnitude. 
    }
    \label{fig:eig_local}
\end{figure}

In this experiment, we populate a $5000 \times 5000$ matrix bandwidth 10 with standard normal entries. Then we symmetrize that matrix by adding its transpose and dividing by 2. After doing this, we first examine the eigenvector localization after different numbers of QR iterations on the matrix.  These results can be seen in \cref{fig:eig_local} where the non-zero entries, those greater than $10^{-10}$, are displayed. Looking at this plot, we can see that much of the localization is achieved in the first 500 iterations, with some improvement after performing 1000 additional iterations, and no noticeable improvement beyond that point. Interestingly, even for a dense matrix with Gaussian entries, we see almost the exact same localization performance.

\begin{figure}[h]
    \centering
    \begin{tikzpicture}[scale = \boxplotscale]
    \newcommand{\matname}{bayer01}
    \newcommand{\Matname}{\textsc{Ones} }
    \pgfplotstableread[col sep=comma]{./csvs/5000_qr_it_banded_10.csv}\data
    \begin{axis}[
        name = axis1,
        ylabel = {$\|A\hat v - \hat \lambda_i \hat v\|_2 / |\hat \lambda_i|$},
        xlabel = {Eigenvalue},
        title = {Relative Residual},
        ymode = log,
        ymajorgrids,
        legend pos = south east,
        scale only axis,
        xlabel near ticks,
        ylabel near ticks,
        ]
        \addplot[50_line]table[x = eig_val, y expr = abs(\thisrow{res_100})]\data;
        \addplot[100_line]table[x = eig_val, y expr = abs(\thisrow{res_200})]\data;
        \addplot[200_line]table[x = eig_val, y expr = abs(\thisrow{res_300})]\data;
        \addplot[300_line]table[x = eig_val, y expr = abs(\thisrow{res_400})]\data;
    \end{axis}
    
    \begin{axis}[
        name = axis2,
        at={(axis1.outer north east)},
        anchor=outer north west,
        ylabel = {$|\lambda_i- \hat{\lambda}_i| / \lambda_i$},
        xlabel = {Eigenvalue},
        title = {Eigenvalue Error},
        ymode = log,
        ymajorgrids,
        legend pos = north east,
        scale only axis,
        xlabel near ticks,
        ylabel near ticks,
        legend style={font=\scriptsize} 
        ]
        \addplot[50_line]table[x = eig_val, y = errs_100]\data;
        \addplot[100_line]table[x = eig_val, y = errs_200]\data;
        \addplot[200_line]table[x = eig_val, y = errs_300]\data;
        \addplot[300_line]table[x = eig_val, y = errs_400]\data;
        
        \legend{100, 200, 300, 400};
    \end{axis}

    \begin{axis}[
        name = axis3,
        at={(axis1.outer south east)},
        anchor = {outer north},
        ylabel = {$\arccos(\langle v_i,\hat{v}_i  \rangle ) / (\|v_i\|_2 \|\hat{v}_i\|_2)$},
        xlabel = {Eigenvalue},
        title = {Eigenvector Error},
        ymode = log,
        ymajorgrids,
        legend pos = south east,
        scale only axis,
        xlabel near ticks,
        ylabel near ticks,
        ]
        \addplot[50_line]table[x = eig_val, y expr = \thisrow{angs_100} / 57.19]\data;
        \addplot[100_line]table[x = eig_val, y expr = \thisrow{angs_200} / 57.19]\data;
        \addplot[200_line]table[x = eig_val, y expr = \thisrow{angs_300} / 57.19 ]\data;
        \addplot[300_line]table[x = eig_val, y expr = \thisrow{angs_400} / 57.19]\data;
    \end{axis}
\end{tikzpicture}
    \caption{Error of \cref{alg:divide-wo-conquer}  after 500 iterations of QR algorithm applied to a $5000 \times 5000$ bandwidth-10 matrix. Matlab's \texttt{eig} function took 8.75 seconds to compute these eigenvalues, while \cref{alg:divide-wo-conquer} with the window size of 300 took 0.74 seconds.}
    \label{fig:qr}
\end{figure}
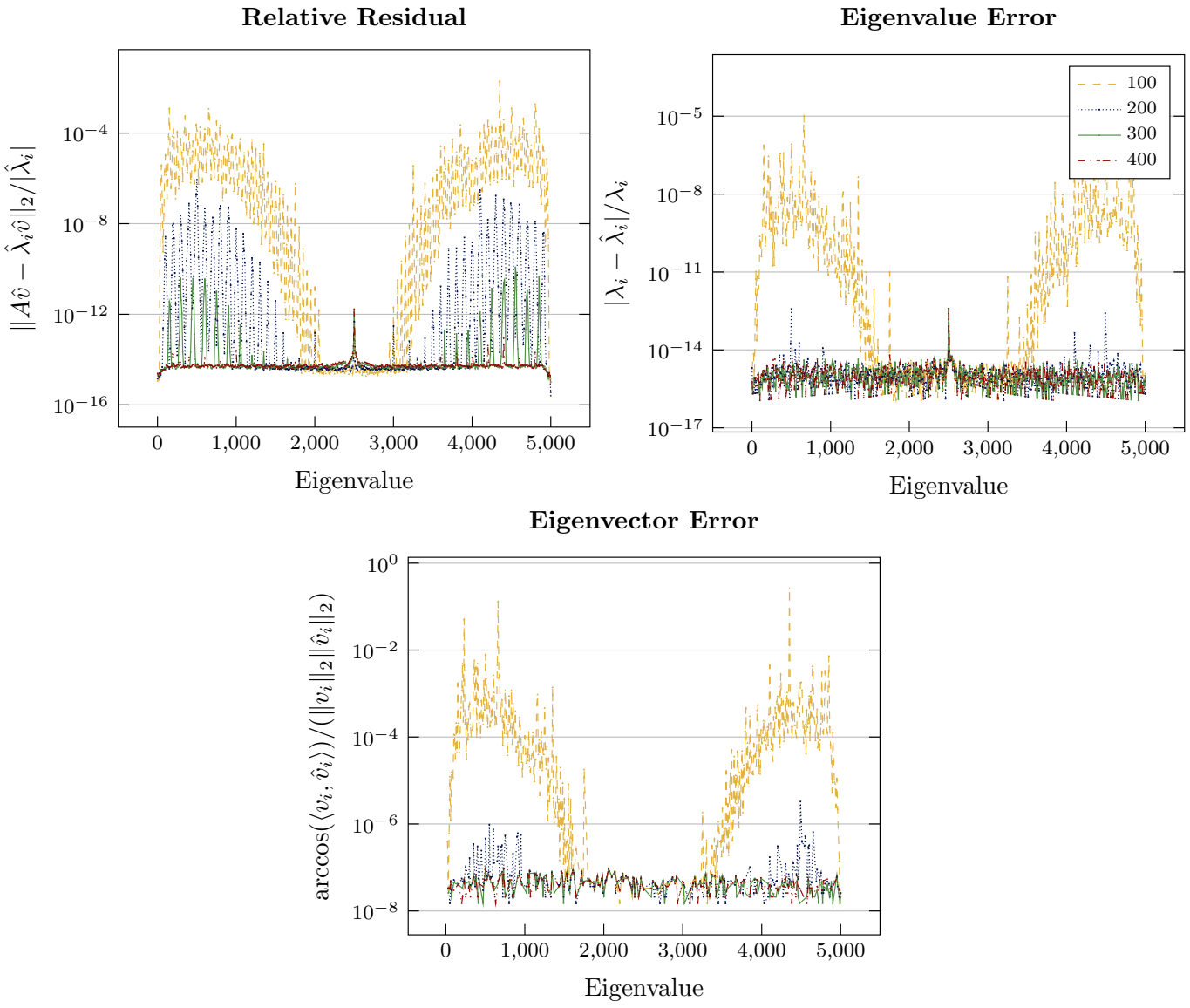

With this in mind, we apply \cref{alg:divide-wo-conquer} to the 500 QR iteration matrix with window sizes of 100, 200, 300, and 400. The results are displayed in \cref{fig:qr}. The \texttt{eig} algorithm computed the decompositions in 8.75 seconds, while \cref{alg:divide-wo-conquer} with a window size of 300 was able to compute the decomposition in 0.74 seconds. We can see that, in addition to this speed-up, \cref{alg:divide-wo-conquer} was able to obtain a $10^{-14}$ error in eigenvalues and $10^{-7}$ error of the eigenvectors computed with \texttt{eig}. We hypothesize that these advantages are greater for larger matrices and may indicate a different approach to solving  symmetric eigenvalue problems based on QR iterations.

\printbibliography[]

\end{document}